\documentclass[12pt,a4paper,reqno]{amsart}

\usepackage[english]{babel}
\usepackage{amsmath}
\usepackage{physics}
\usepackage{amssymb}
\usepackage{graphicx}
\usepackage{mathtools}
\usepackage{amsthm}
\usepackage{enumitem}
\usepackage{tikz}
\usepackage{stmaryrd}
\usepackage{mathrsfs}
\usepackage{hyperref}
\usepackage[utf8]{inputenc}
\usepackage{tikz-cd}
\usepackage[T1]{fontenc}
\usepackage{txfonts}
\usepackage{lipsum}
\usepackage[hyperpageref]{backref}
\usetikzlibrary{shapes,arrows,calc,decorations.pathmorphing}

\numberwithin{equation}{section}
\allowdisplaybreaks
\let\oldpart\part
\def\part{\newpage\oldpart}

\hypersetup{
	linktoc=all,
	colorlinks=true,
	citecolor=magenta,
}

\long\def\eprint#1{\href{https://arxiv.org/abs/#1}{arXiv:#1}}

\makeatletter
\protected\def\Crefnameitem#1#2#3{%
	\@ifnextchar[{\Crefnameitem@first{#1}{#2}{#3}}%
	{\Crefnameitem@first{#1}{#2}{#3}[\textup]}%
}
\def\Crefnameitem@first#1#2#3[#4]{%
	\@ifnextchar[{\Crefnameitem@second{#1}{#2}{#3}{#4}}%
	{\Crefnameitem@second{#1}{#2}{#3}{#4}[(\alph*)]}%
}
\def\Crefnameitem@second#1#2#3#4[#5]{%
	\Crefname{#1enumi}{#2}{#3}%
	\AtBeginEnvironment{#1}{%
		\crefalias{enumi}{#1enumi}%
		\setlist[enumerate,1]{label={#4{#5}.},ref={#5}}%
	}%
}
\makeatother

\theoremstyle{plain}
\newtheorem{thm}{Theorem}[section]
\newtheorem*{theorem*}{Theorem}

\newtheorem{lm}[thm]{Lemma}

\newtheorem{coro}[thm]{Corollary}

\newtheorem{theorem}[thm]{Theorem}
\newtheorem{proposition}[thm]{Proposition}

\newtheorem{lemma}[thm]{Lemma}
\newtheorem{corollary}[thm]{Corollary}

\newtheorem{thmalph}{Theorem}
\newtheorem{coralph}[thmalph]{Corollary}

\def\customgenericname{}
\newtheorem{innercustomgeneric}{\customgenericname}
\long\def\newcustomtheorem#1#2{%
	\newenvironment{#1}[1]
	{\def\customgenericname{#2}%
		\def\theinnercustomgeneric{##1}%
		\innercustomgeneric}
	{\endinnercustomgeneric}%
}
\newcustomtheorem{customthm}{Theorem}

\theoremstyle{definition}
\newtheorem{example}[thm]{Example}
\newtheorem{df}[thm]{Definition}
\newtheorem{remark}[thm]{Remark}

\newtheorem{notation}[thm]{Notation}
\newtheorem{definition}[thm]{Definition}

\def\N{\mathbb{N}}
\def\Z{\mathbb{Z}}
\def\Q{\mathbb{Q}}

\def\C{\mathbb{C}}
\def\H{\mathbb{H}}

\def\ra{\rightarrow}
\def\ssq{\subseteq}

\def\op{\oplus}
\def\o{\otimes}

\def\<{\langle}
\def\>{\rangle}

\def\ds{\dots}

\def\la{\lambda}

\def\al{\alpha}
\def\si{\sigma}

\def\b{\beta}

\def\Om{\Omega}

\def\g{\mathfrak{g}}
\def\h{\mathfrak{h}}

\def\sl{\mathfrak{sl}}
\def\gl{\mathfrak{gl}}
\def\n{\mathfrak{n}}

\def\vac{\mathbf{1}}
\def\A{\mathsf{A}}
\def\U{\mathsf{U}}
\def\scrU{\mathscr{U}}
\def\fA{\mathfrak{A}}

\def\rN{\mathrm{N}}
\def\L{\mathsf{L}}
\def\sR{\mathsf{R}}

\def\Adm{\mathsf{Adm}}
\def\Mod{\mathsf{Mod}}
\def\Ord{\mathsf{Ord}}
\def\Ocat{\mathcal{O}}
\def\HC{\mathcal{HC}}

\def\Coind{\operatorname{Coind}}
\def\can{\mathrm{can}}
\def\scrI{\mathscr{I}}

\def\LL{\mathcal{L}}
\def\VV{\mathbb{V}}

\def\Hom{\mathrm{Hom}}

\def\End{\mathrm{End}}

\def\gr{\mathrm{gr}}
\def\Id{\mathrm{Id}}
\def\wt{\mathrm{wt}}

\def\spn{\mathrm{span}}

\def\rk{\operatorname{rank}}

\def\ker{\operatorname{Ker}}

\def\ad{\mathrm{ad}}

\def\Ann{\mathrm{Ann}}

\def\ch{\mathrm{ch}}

\def\Ext{\operatorname{Ext}}

\def\O{\mathcal{O}}
\def\CC{\mathcal{C}}

\def\lb{\llbracket}
\def\rb{\rrbracket}
\def\fin{\mathsf{fin.}}

\def\pp{\mathrm{pp}}

\def\Wb{\overline{W}}

\def\Mbar{\overline{\mathscr{M}}}

\def\Sym{\operatorname{Sym}}
\def\Rel{\mathrm{Rel}}
\def\Specm{\operatorname{Specm}}
\DeclareSymbolFont{yhlargesymbols}{OMX}{yhex}{m}{n}
\DeclareMathAccent{\widetriangle}{\mathord}{yhlargesymbols}{"E6}

\begin{document}
	\title[Strong identities and genus-one coinvariants]{Strong identities and vector bundles of genus-one coinvariants for admissible affine vertex algebras}

	\author{Viktor Alekseev}
	\address{Department of Mathematics, University of Pennsylvania, Philadelphia, PA, 19104}
	
	\author{Jianqi Liu}
	\address{Department of Mathematics, New Uzbekistan University, Tashkent, Uzbekistan}
	\email{j.liu@newuu.uz}

	\maketitle
	
	\begin{abstract}
In this paper, we prove that the sheaves of coinvariants of ordinary modules
over the simple affine vertex operator algebra (VOA) $L_k(\g)$ at admissible level $k$ form
vector bundles over the moduli space $\overline{\mathscr M}_{1,n}$ of stable genus-one curves with $n$
marked points. The coherence of these sheaves follows from propagation of
vacua and the quasi-lisse property of $L_k(\g)$. To obtain the local freeness of these sheaves, we also prove
that $L_k(\g)$ satisfies the strong identity condition of Damiolini-Gibney-Krashen. For this condition, we use a more general characterization of this condition together with properties of Harish-Chandra bimodules for $\g$. In particular, at nonintegral admissible levels, $L_k(\g)$ gives a new class of
irrational and non-$C_2$-cofinite VOAs that satisfy the strong identity
condition, in addition to the Heisenberg VOAs and the $\beta\gamma$ system. As a consequence, all irreducible $\N$-gradable $L_k(\g)$-modules, including the non-ordinary ones, are generalized Verma modules associated to their
respective bottom-degree $A(L_k(\g))$-modules.
	\end{abstract}

	\section{Introduction}\label{sec:intro}
	
	{Sheaves of genus-one VOA-coinvariants and conformal blocks are fundamental to the study of modular
invariance for VOAs and the associated conformal field theory \cite{Z,MS89,GL25}. These sheaves carry a
		projectively flat connection with logarithmic singularities along the boundary of the moduli
		space of stable pointed curves \cite{DGT21}. 	We prove that, for every admissible level $k$ \cite{KW88}, the sheaves of coinvariants of ordinary
		modules over the simple affine vertex algebra $L_k(\g)$ are vector bundles on the moduli space
		$\Mbar_{1,n}$ of stable $n$-pointed curves of genus one, for all $n\geq1$.

In contrast to the genus-zero case, the boundary of $\Mbar_{1,n}$ contains
curves with non-separating nodes.  Hence our previous method for proving the
vector bundle property for coinvariants of admissible affine VOAs over $\Mbar_{0,n}$ in
\cite{AL26} does not carry over to the genus-one case. The new methods we
develop in this paper use results from Lie theory, including the quasi-lisse
property of $L_k(\g)$, the theory of Harish--Chandra bimodules, and character
theory in category $\O$, together with geometric tools such as propagation
of vacua, the lifting of principal parts on genus-one curves, and the
smoothing of nodes via mode transition algebras.

For $C_1$-cofinite VOAs, smoothing and the local freeness of the sheaves of coinvariants with irreducible $\N$-gradable modules at the marked points were shown to be equivalent to the strong identity condition of VOAs \cite{DGK25}. 
However, this condition is difficult to verify for irrational VOAs. Many irrational VOAs do not satisfy this condition,
including the universal Virasoro VOAs \cite{DGK25}, the universal affine
VOAs $V^k(\sl_2)$ at noncritical levels \cite{Cai26}, and the Heisenberg
		orbifold $M(1)^+$ \cite{GL26}. 
On the other hand, under a suitable finiteness assumption, the strong identity condition is equivalent to the statement that the category of $A(V)$-modules and the category of $\N$-gradable $V$-modules are equivalent under 
 the generalized Verma module functor $\Phi^\L$
\cite{GL26}, and all rational VOAs satisfy this condition \cite{DGK24,DGK25}. The only irrational VOAs that are known to satisfy this condition are the Heisenberg VOAs $M(1)$ \cite{DGK24} and the $\beta\gamma$-system VOAs of central charge $2$ \cite{BFOY27}. Both are free-field vertex algebras. In proving the genus-one smoothing
property, we also give a large class of irrational, non-free-field vertex
algebras that satisfy the strong identity condition, namely the simple affine
vertex algebras $L_k(\g)$ at non-integral admissible levels.

\subsection{The main theorems and consequences}
Let $\Ocat_{k,\Ord}$ be the category of ordinary $L_k(\g)$-modules
that belong to the category $\O_k$ of $\hat{\g}$-modules. The main theorem
of \cite{A16} shows that $\Ocat_{k,\Ord}$ is semisimple, with simple
objects $\{\hat L_k(\la): \la\in\Pr_{\Z}^k\}$. For
$W^1,\dots,W^n\in\Ocat_{k,\Ord}$, let $\VV_{1,n}(L_k(\g);W^\bullet)$
denote their sheaf of coinvariants on $\Mbar_{1,n}$ \cite{DGT21,DGT24}.
Its fibre at a closed point $(C,P_\bullet)$ is the space of coinvariants
$[W^\bullet]_{(C,P_\bullet)}$. If the level $k$ is positive integral, these sheaves are defined in \cite{TUY} under the name ``covacua''.
The following is our first main theorem
(see Corollary~\ref{thm:bundle}).

		\begin{thmalph}\label{thmA}
			Let $k$ be admissible, $n\geq1$, and let $W^1,\dots,W^n$ be ordinary $L_k(\g)$-modules. Then
			$\VV_{1,n}(L_k(\g);W^\bullet)$ is a vector bundle on $\Mbar_{1,n}$.
		\end{thmalph}
Theorem~\ref{thmA}, together with the main theorem of \cite{AL26}, exhibits
a rational core of $L_k(\g)$ through the geometry of its coinvariants in
genera zero and one. As in the case of a rational $C_2$-cofinite VOA,
the coinvariants of ordinary modules form vector bundles in genera zero and one.
This fits into a broader picture in which admissible affine vertex algebras
are far from pathological. Kac and Wakimoto introduced the admissible levels
as those at which the characters of finitely many highest-weight $\hat{\g}$-modules
span an $\mathrm{SL}(2,\Z)$-invariant space \cite{KW88,KW89}. Arakawa showed
that these modules are exactly the $\hat L_k(\la)$ with $\la\in\Pr^k$ \cite{A16}.
The associated variety of $L_k(\g)$ lies in the nilpotent cone
\cite[Theorem~5.3.1]{A15}, so $L_k(\g)$ is quasi-lisse \cite{AK18}, and its
ordinary modules form a semisimple braided tensor category \cite{CHY18}.
Algebraically, the ordinary module category $\Ocat_{k,\Ord}$ behaves like
the module category of a rational VOA. For admissible levels $k\notin\Z_{\geq0}$, the vector bundle property of genus-one coinvariants remained the only open case, since coherence already fails for $L_{-1/2}(\sl_2)$ on $\Mbar_{2,1}$ (Remark~\ref{rem:higher-genus}), and we proved the vector bundle property for coinvariants of ordinary $L_k(\g)$-modules on $\Mbar_{0,n}$ in \cite[Theorem~A]{AL26}.

In other to handle the non-separating nodes for the boundary components of $\Mbar_{1,n}$, we prove the strong identity condition of Damiolini, Gibney and Krashen
		\cite{DGK25}. Let $\A=A(V)$ be the Zhu algebra of the VOA $V$ \cite{Z}. The 
		\emph{mode transition algebra} is defined by $\fA=\Phi^\L(\A)\o_\A\Phi^\sR(\A)$, where $\Phi^\L$ and $\Phi^\sR$ are the left and right
		generalized Verma module functors, respectively. 
	Coinvariants at a nodal curve are the coinvariants of
		its partial normalization with $\fA$ inserted at the two preimages of the node
		\cite[Lemma~4.4.4]{DGK25}. For each degree $d\geq 0$, the diagonal part $\fA_d=\Phi^\L(\A)_d\o_\A\Phi^\sR(\A)_{-d}$ is an
		associative algebra under the natural pairing. An element $\scrI_d\in\fA_d$ is a \emph{strong identity} if it acts as the identity on
		$\Phi^\L(\A)_d$ and on $\Phi^\sR(\A)_{-d}$, and $V$ satisfies the \emph{strong identity condition}
		if every $\fA_d$ has one (Definition~\ref{df:strongunit}).} 
This is exactly the condition under
	which nodes can be smoothed, with the element $\sum_d\scrI_dq^d$ gives rise to the formal smoothing isomorphism \cite[Theorem~5.0.3]{DGK25}. 

 {For the affine VOA $L_k(\g)$ at admissible level $k$, the Zhu algebra decomposes as a product of ideal blocks
 	$\A\cong\prod_{[\la]\in[\Pr^k]}U(\g)/J_\la$ \cite[Theorem~3.4]{AvE23}. 
 	However, unlike in the rational case, some blocks $U(\g)/J_\la$ can be infinite-dimensional.
 	Each such block is the image of $U(\g)$ in $\End_\C(L(\la))$, where $L(\la)$ is the bottom degree of the corresponding non-ordinary module.
 	In genus one, strong identities are needed on all blocks. The following is our second main theorem (see Theorem~\ref{thm:strongunit}). 
		
		\begin{thmalph}\label{thmB}
			Let $k$ be an admissible level. Then $L_k(\g)$ satisfies the strong identity condition. 
	Moreover, for every
			$d\geq0$, the left induced module $\Phi^\L(\A)_d$ is a finitely generated projective right $\A$-module and
			$\fA_d\cong\End_{\A^{\mathrm{op}}}(\Phi^\L(\A)_d)$.
		\end{thmalph}
		
Note that Theorem~\ref{thmB} holds for simple Lie algebras $\g$ of all types and for all admissible levels, both principal and coprincipal. As a consequence for the representation theory of $L_k(\g)$, Corollary~\ref{cor:simple} shows that every $\N$-gradable $L_k(\g)$-module generated by its lowest degree is isomorphic to the generalized Verma module associated to its lowest degree. In particular, given an irreducible $\A$-module $S=L(\la)$, including the case where $L(\la)$ is infinite-dimensional, the VOA-theoretic generalized Verma module $\Phi^\L(S)=\bar{M}(S)$ \cite{DLM98} has no singular vectors of positive degree and is irreducible as an $L_k(\g)$-module.
		
One of the most interesting cases is when there is only one marked point and the ordinary $L_k(\g)$-module attached at this point is the VOA $L_k(\g)$ itself. In this case, the dual bundle $\mathscr C(L_k(\g))=\VV_{1,1}(L_k(\g);L_k(\g))^\vee$ is the bundle of {\em conformal blocks}, or ``vacua'' in \cite{TUY}. It is closely related to the modular invariance properties of VOAs \cite{MS89,Z,Hu08a,GL25,AvEL26}. Roughly speaking, for a good VOA $V$, the pullback of the analytification of $\mathscr C(V)$ to $\H$ admits a flat connection and has a global horizontal frame given by the trace functions associated to the irreducible $V$-modules \cite{Z,GL25}. Due to the appearance of non-ordinary modules in the representation theory of $L_k(\g)$, one has to modify the usual definition of VOA trace functions for these modules by inserting a charge term defined by Cartan elements so that the traces are well defined \cite{KW88,KW89,AvEL26}, and the usual VOA conformal block becomes a ``charged'' conformal block. But for uncharged coinvariants and conformal blocks, although we have not obtained an analogous result about trace frames, we have a result about the rank of this bundle. The following is our last main theorem (see Corollary~\ref{cor:rank}).

		\begin{coralph}\label{corC}
			Let $k$ be an admissible level. Then the vector bundle $\VV_{1,1}(L_k(\g);L_k(\g))$ on $\Mbar_{1,1}$ has rank
			$|[\Pr^k]|$, the number of blocks of $\A$.
		\end{coralph}
		} 
	
	\subsection{Outline of the proof}\label{subsec:outline}

Theorem~\ref{thmA} follows from Theorem~\ref{thmB} and the coherence of the sheaves $\VV_{1,n}(L_k(\g);W^\bullet)$
	(Theorem~\ref{thm:coherence}) by \cite[Corollary~5.2.6]{DGK25}.
	
	\emph{A criterion for strong identities} (Section~\ref{sec:mta}). For any VOA, we first prove that
	strong identities in degree $d$ exist if and only if $\Phi^\L(\A)_d$ is a finitely generated
	projective right $\A$-module and its pairing with $\Phi^\sR(\A)_{-d}$ is perfect
	(Theorem~\ref{thm:crit}). A similar criteria can be found in \cite[Theorem 7.4]{GL26} in a more general setting. 
	 Let $\mathsf Z_d\ssq\A$ be the ideal spanned by the values of this pairing.
	If $\fA_d$ has a strong identity and $\mathsf Z_d$ is unital, then $\fA_d$ and $\mathsf Z_d$
	are Morita equivalent \cite[Theorem~3.2.1]{DGK24}. For a
	rational vertex algebra, $\A$ is finite-dimensional and semisimple, and a strong identity is a sum
	over dual bases \cite[Remark~3.4.6]{DGK25}.
	
	\emph{Strong identities for $L_k(\g)$} (Section~\ref{sec:admissible}). We verify the criterion
	block by block with Harish-Chandra bimodules. The functor $X\mapsto X\o_{U(\g)/J_\la}L(\la)$ is
	fully faithful on the Harish-Chandra bimodules annihilated by $J_\la$ on the right \cite{BG80}. It
	sends $\Phi^\L(\A_\la)_d$, a quotient of $F_d\o U(\g)/J_\la$ with $F_d$ finite-dimensional, to a
	quotient of $F_d\o L(\la)$. All composition factors of $F_d\o L(\la)$ have highest weights that
	are dominant regular for their integral Weyl group, by the Kac--Wakimoto character formula
	\cite[Theorem~1]{KW88}. So $F_d\o L(\la)$ is semisimple, and $\Phi^\L(\A_\la)_d$ is a direct
	summand of the free module $F_d\o U(\g)/J_\la$ (Proposition~\ref{prop:projectivityofPhiL}). The
	same functor carries the pairing to the canonical map from $\Phi^\L(L(\la))$ to the coinduced
	module, which is bijective because both modules are $\hat L_k(\la)$ \cite{A16}
	(Proposition~\ref{lm:affine-theta-isomorphism}).
	
	\emph{Coherence} (Section~\ref{subsec:bundle-coherent}). Coinvariants are coherent in every genus
	for $C_2$-cofinite vertex algebras \cite[Corollary~4.2]{DGK22}, and in genus zero for vertex
	algebras strongly generated in degree one \cite[Corollary~A]{DG23}; $L_k(\g)$ is not
	$C_2$-cofinite for $k\notin\Z_{\geq0}$. We filter the coinvariants by the number of modes of $\g$.
	On a curve of genus one, the principal parts of functions regular away from the marked points span
	all principal parts up to a simple pole at one point $Q$ of the core
	(Proposition~\ref{prop:sections_split}). The remaining modes act on a vacuum inserted at $Q$, so the
	associated graded is a quotient of the $\g$-coinvariants of $W(0)\o R_V$, where $W(0)$ is the
	lowest degree of $W^1\o\cdots\o W^n$ and $R_V=V/C_2(V)$. These are finite-dimensional because the
	associated variety of $L_k(\g)$ lies in the nilpotent cone \cite[Theorem~5.3.1]{A15}
	(Proposition~\ref{prop:finite}).
	
	\emph{The rank} (Section~\ref{subsec:rank}). At the rational nodal curve, modes of $\g$ reduce
	every coinvariant to the vacuum tensored with an element of $\A$, modulo commutators. Conversely,
	every trace $\tau$ on $\A$ defines a conformal block $v\o x\o y\mapsto\tau(y\star Y(v,1)x)$ there.
	Each block $U(\g)/J_\la$ has a one-dimensional space of traces, spanned by the projection to the
	centre of $U(\g)$ followed by the central character of $L(\la)$.
	
	\section*{Acknowledgment}
We would like to thank Professor Angela Gibney for valuable discussions and useful comments
on this paper, and for helping us prove the coherence of the sheaves of genus-one coinvariants
in Section~\ref{sec:bundle}.

	\section*{Use of AI tools}
We used Claude (Anthropic) to search the literature, in particular for the classical results on
Harish-Chandra bimodules used in Section~\ref{sec:admissible}, to discuss how they apply to the
criterion of Theorem~\ref{thm:crit}, and to edit the language of the manuscript.
All mathematical content and the text are the authors' own. The authors wrote out and checked
every argument by hand, and take full responsibility for the paper.
	
	
	
	
	
	\tableofcontents
	
	\section{Mode transition algebras}\label{sec:mode-prelim}
	
	\subsection{Basics of VOAs}
	For the general definitions of vertex operator algebras (VOAs) and their modules, we refer to
	\cite{FLM,FHL,DL,LL}. Throughout this paper, $V=\bigoplus_{n\geq0}V_n$ is of CFT-type, with
	$V_0=\C\vac$. We write $Y_M(a,z)=\sum_{n\in\Z}a_nz^{-n-1}$ for the vertex operator on a module $M$.
	An {\bf admissible $V$-module} is a weak module $M=\bigoplus_{d\geq0}M(d)$ such that
	\begin{equation}\label{admcondition}
		a_nM(d)\ssq M(d+\wt a-n-1)
	\end{equation}
	for homogeneous $a\in V$. Thus $\deg(a_n)=\wt a-n-1$. The category of admissible $V$-modules is denoted by $\Adm(V)$. 
	
	For an ordinary module of conformal weight
	$h$, the space $M(d)=M_{h+d}$ is a finite-dimensional $L(0)$-eigenspace of eigenvalue $h+d$ for all $d\geq 0$. The category of ordinary $V$-modules is denoted by $\Ord(V)$. 
	
	The {\bf Borcherds' Lie algebra} \cite{B86} is
	\[
	L(V)=\frac{V\o\C[t,t^{-1}]}{\nabla(V\o\C[t,t^{-1}])},\qquad
	\nabla=L(-1)\o\Id+\Id\o\frac{d}{dt}.
	\]
	Writing $a_{[n]}$ for the class of $a\o t^n$, its bracket and grading are
	\[
	[a_{[m]},b_{[n]}]=\sum_{j\geq0}\binom{m}{j}(a_jb)_{[m+n-j]},
	\]
	\begin{equation}\label{eq:degofLV}
		\deg(a_{[n]})=\wt a-n-1.
	\end{equation}
	We use the triangular decomposition $L(V)=L(V)_-\op L(V)_0\op L(V)_+$ by negative, zero,
	and positive degree.
	
	\begin{df}\cite{Z}\label{def:AV}
		The {\bf Zhu algebra} $\A=A(V)$ is the quotient $V/O(V)$, where
		\[
		O(V)=\spn\left\{\Res_{z=0}Y(a,z)b\frac{(1+z)^{\wt a}}{z^2}:a,b\in V,\ a\text{ homogeneous}\right\}.
		\]
		Its associative product is
		\begin{equation}\label{eq:prodAV}
			[a]\ast[b]=\Res_{z=0}[Y(a,z)b]\frac{(1+z)^{\wt a}}{z}.
		\end{equation}
		
		For a weak $V$-module $W$, the space
		\begin{equation}\label{eq:2.7}
			\Om(W)=\{w\in W:a_nw=0\text{ whenever }\wt a-n-1<0\}
		\end{equation}
		is a left $\A$-module, with $[a]$ acting as $o(a)=a_{\wt a-1}$.
		The contragredient construction induces the anti-involution \cite{FHL,Z}
		\begin{equation}\label{eq:involutionA}
			\bar\theta:\A\ra\A^{\mathrm{op}},\qquad [a]\mapsto[e^{L(1)}(-1)^{L(0)}a].
		\end{equation}
		Denote the category of left $\A$-modules by $\mathsf{Mod}(\A)$. 
	\end{df}
	\subsection{Universal enveloping algebra $\scrU$ associated to a VOA $V$}
	In this subsection, we recall the constructions of the universal enveloping algebra $\scrU=\scrU(V)$ associated to a VOA $V$, see \cite{FZ92,FBZ04,DY12,DGK25}. We mainly adopt the construction and notation in \cite[Section 2]{DGK25}.
	
	Denote $U(L(V))$ by $\U$ for short. The degree of elements in Borcherds' Lie algebra $L(V)$ \eqref{eq:degofLV} gives rise to a graded algebra structure on $\U$:
	$$
	\U=\bigoplus_{d\in \Z} \U_d,\quad \U_d=\spn\left\{a^1_{[n_1]}\ds a^r_{[n_r]}\in \U: \sum\limits_{i=1}^{r}\left(\wt a^i-n_i-1\right)=d \right\}.
	$$
	Let $\U_{\leq -n}=\sum_{d\leq -n} \U_d$, which makes $\U$ a split-filtered associative algebra $\U=\bigcup_{n\in \Z} \U_{\leq -n}$. Define
	\begin{equation}\label{eq:nei}
		\rN^n_\L \U=\U\cdot \U_{\leq -n}=\U\cdot L(V)_{\leq -n},\quad 	\rN^n_\sR \U=\U_{\geq n}\cdot \U=L(V)_{\geq n}\cdot \U.
	\end{equation}
	where $L(V)_{\leq -n}=\spn\{a_{[k]}\in L(V): \deg(a_{[k]})\leq -n\}$, see \cite[Lemma 2.4.2]{DGK25}. $L(V)_{\geq n}$ is defined in a similar way. Since the identity $1=\vac_{[-1]}$ of $\U$ is contained in $\U_{\leq 0}$ and $\U_{\geq 0}$, we have $\rN^n_\L \U=\U=\rN^n_\sR \U	$ if $n\leq 0$. 
	
	The left ideals $\{\rN^n_\L \U:n\in \Z_{\geq 0}\}$ is a system of neighborhood of $0$ in $\U$, which gives a canonical seminorm on $\U$, see \cite[Definition A.6.1]{DGK25}. One can restrict these seminorms to the graded parts $\U_d$ of $\U$: 
	\begin{equation}\label{eq:completion}
		\rN^n_\L \U_d:=(\U\cdot \U_{\leq -n})_d=\sum_{j\leq -n} \U_{d-j}\cdot \U_j,\quad  	\rN^n_\sR \U_d=(\U_{\geq n}\cdot \U)_d=\sum_{i\geq n} \U_i\cdot \U_{d-i}.
	\end{equation}
	In particular, $\rN^n_\L \U_d=\rN^{n+d}_\sR \U_d$ for any $d\in \Z$. Define the completion
	$$
	\hat{\U}_d:=\varprojlim_n\frac{\U_d}{\rN^n_\L \U_d}=\varprojlim_n\frac{\U_d}{\rN^{n+d}_\sR \U_d}\quad \mathrm{and}\quad \hat{\U}:=\bigoplus_{d\in \Z} \hat{\U}_d. 
	$$


	Let $J\subset \hat{\U}$ be the graded ideal generated by the Jacobi relations, and let $\bar{J}\ssq \hat{\U}$ be the closure of $J$ with respect to the seminorm defined by the image of neighborhoods \eqref{eq:nei} in $\hat{U}$. Define
	$$\scrU=\scrU(V):=\hat{\U}/\bar{J}=\bigoplus_{d\in \Z} \scrU_d.$$
	Then $\scrU$ is a graded complete seminormed associative algebra with respect to the canonical seminorm induced by the image of neighborhoods \eqref{eq:nei}. $\scrU$ is called the {\bf universal enveloping algebra of the VOA $V$}. The left and right neighborhoods at $0$ of $\scrU$  are given by 
	\begin{equation}\label{eq:nebors}
		\rN^n_\L \scrU=\scrU\cdot \scrU_{\leq -n}\quad \mathrm{and}\quad  	\rN^n_\sR \scrU=\scrU_{\geq n}\cdot \scrU,
	\end{equation}
	with $	\rN^{n+1}_\L \scrU_0=\sum_{j \geq n+1} \scrU_j\cdot \scrU_{-j}=	\rN^{n+1}_\sR \scrU_0$, for any $n\geq 0$.
	
	The contragredient modules action map $\theta$ induces an anti-involution of rings
	\begin{equation}\label{eq:involution}
		\theta: \scrU\ra \scrU^{\mathrm{op}},\quad \theta(a_{[n]})=\sum_{j\geq 0}\frac{(-1)^{\wt a}}{j!} (L(1)^ja)_{[2\wt a-n-j-2]},
	\end{equation}
	such that $\theta(\scrU_n)=\scrU_{-n}$ and $\theta(\rN^n_\L \scrU)=\rN^n_\sR \scrU$, for any $n\in \N$, see \cite[Lemma 3.4.4]{DGK25}.

	\begin{lm}\cite{FZ92,H17}\label{lm5.1}
		The Zhu algebra $\A=A(V)$ and its higher-level generalization $\A_n=A_n(V)$ \cite{DLM2}, with $\A_0=\A$, have the following identification as associative algebras
		\begin{equation}\label{eq:AnV}
			\A_n\cong\frac{\scrU_0}{\rN^{n+1}_\L \scrU_0}=\frac{\scrU_0}{\rN^{n+1}_\sR \scrU_0}=\frac{\scrU_0}{\sum_{j \geq n+1} \scrU_j\cdot \scrU_{-j}},\quad n\geq 0. 
		\end{equation}
	\end{lm}
	
	In particular, the isomorphism 	$\theta: \scrU\ra \scrU^{\mathrm{op}}$ \eqref{eq:involution} induces an isomorphism $\bar{\theta}: \A_n\ra \A_n^{\mathrm{op}}$, which is precisely the anti-involution $	\bar{\theta}: \A\ra \A^{\mathrm{op}}$ \eqref{eq:involutionA}  when $n=0$. 
	
	A left $\scrU$-module $W$ is called {\bf exhaustive} if
	\begin{equation}\label{eq:defcontinuousdiscrete}
		W=\bigcup_{d\geq0}\Om_d(W),\qquad
		\Om_d(W)=\{w\in W:(\rN^{d+1}_\L\scrU).w=0\}.
	\end{equation}
	Similarly, a right $\scrU$-module $W'$ is called {\bf exhaustive} if, for every
	$w'\in W'$, there exists $q\geq0$ such that $w'\cdot\rN^q_\sR\scrU=0$.
	
	Exhaustive left $\scrU$-modules are the weak $V$-modules, and $\Om_0(W)=\Om(W)$
	\cite[Section 3.1]{DGK25}. The generalized Verma module associated to a left $\A$-module $S$ is
	\begin{equation}\label{eq:PhiL}
		\Phi^\L(S)=(\scrU/\rN^1_\L\scrU)\o_{\scrU_0}S.
	\end{equation}
	It is an admissible $V$-module with bottom degree $S$, and satisfies
	\[
	\Hom_V(\Phi^\L(S),W)\cong\Hom_\A(S,\Om(W))
	\]
	for weak $V$-modules $W$ \cite[Theorem 6.2]{DLM98}. In particular, $(\Phi^\L\dashv \Om): \Mod(\A)\leftrightarrow \Adm(V)$ is a pair of adjoint functors. 
	
	\subsection{The mode transition algebras $\fA_d$ }

	Note that the neighborhood $\rN^1_\L \scrU$ (resp. $\rN^1_\sR \scrU$) contains all the negatively (resp. positively) graded subspaces of $\scrU$, see \eqref{eq:completion} and \eqref{eq:nebors}. Hence the quotient modules in \eqref{eq:PhiL} and \eqref{eq:PhiR} have gradations 
	\begin{equation}\label{eq:gradationleftright}
		\scrU/	\rN^1_\L \scrU=\bigoplus_{n=0}^\infty(\scrU/	\rN^1_\L \scrU)_n,\quad \scrU/\rN^1_\sR \scrU=\bigoplus_{m=0}^\infty (\scrU/\rN^1_\sR \scrU)_{-m}.
	\end{equation}
	By Lemma~\ref{lm5.1}, the degree-zero parts of both quotients are $\A$. The induced grading is
	\begin{equation}\label{eq:admgrading}
		\Phi^\L(S)_{n}=(\scrU/\rN^1_\L\scrU)_n\o_{\scrU_0}S,\qquad n\geq0.
	\end{equation}
	Similarly, for a right $\A$-module $S$, let
	\begin{equation}\label{eq:PhiR}
		\Phi^\sR(S)=S\o_{\scrU_0}(\scrU/\rN^1_\sR\scrU).
	\end{equation}
	This is a right $\scrU$-module concentrated in nonpositive degrees, with bottom degree $S$.
	The anti-involution \eqref{eq:involution} turns it into a left module by $u.s=s.\theta(u)$,
	with degrees reversed; on the bottom degree this action is $a.s=s.\bar\theta(a)$.
	
	\begin{lm}\label{lm:star}\cite[Lemma B.2.1]{DGK25}
		There is a natural linear isomorphism 
		$$\left(\scrU/	\rN^1_\sR \scrU\right)\o _\scrU \left(\scrU/	\rN^1_\L \scrU\right)\ra \A,\quad \bar{\al}\o \bar{\b}\mapsto \al\star \b,$$
		where $\al,\b\in \scrU$ are homogeneous, and 
		\begin{equation}\label{eq:star}
			\al\star \b=\begin{cases}
				0&\mathrm{if}\ \deg (\al)+\deg (\b)\neq 0\\
				[\al\b]_0&\mathrm{if}\ \deg(\al)+\deg(\b)=0,
			\end{cases}
		\end{equation}
		where $[\al\b]_0$ is the equivalent class of $\al\b\in \scrU_0$ in $\A=\scrU_0/	\rN^1_\L \scrU_0$.
	\end{lm}
	
	\begin{df}\cite[Section 3.2]{DGK25}\label{df:mta}
		The {\bf mode transition algebra} $\fA=\fA(V)$ associated to a VOA $V$ is defined as the following vector space
		$$
		\fA=\Phi^\sR(\Phi^\L(\A))=(\scrU/	\rN^1_\L \scrU)\o _{\scrU_0} \A\o_{\scrU_0} (\scrU/\rN^1_\sR \scrU),
		$$
		equipped with associative product induced by $\star$ \eqref{eq:star}. More precisely, 
		\begin{enumerate}[label=(\alph*)]
			\item   The gradations \eqref{eq:gradationleftright} give rise to a bigrading	$\fA=\bigoplus_{n,m\in \N} \fA_{n,-m}$, where 
			\begin{equation}\label{eq:defAn-m}
				\fA_{n,-m}=(\scrU/	\rN^1_\L \scrU)_{n}\o _{\scrU_0} \A\o _{\scrU_0} (\scrU/\rN^1_\sR \scrU)_{-m}.
			\end{equation}
			\item 	The product $\star$ on $\fA$ satisfies for $i,j,k,l\in \N$, 
			$$\fA_{i,-j}\star \fA_{k,-l}\ssq \delta_{j,k}\fA_{i,-l}.$$
			More precisely, for $\b^i\o a\o \al^{-j}\in \fA_{i,-j}$ and $\b^k\o b\o \al^{-l}\in \fA_{k,-l}$, we have 
			\begin{equation}\label{eq:defofprodonmta}
				\left(\b^i\o a\o \al^{-j}\right) \star \left(\b^k\o b\o \al^{-l}\right)= \b^i\o a\cdot [\al^{-j}\b^k]_0\cdot b\o \al^{-l}\in \delta_{j,k}\fA_{i,-l},
			\end{equation}
			where we identify $\A\o_{\scrU_0} \A\o_{\scrU_0} \A\cong \A$, with $a\o  [\al^{-j}\b^k]_0\o b\mapsto a\cdot [\al^{-j}\b^k]_0\cdot b$. 
			\item 	In particular, 
			$\fA_d=\fA_{d,-d}$ is an associative algebra under $\star$, called the {\bf $d$-th mode transition algebra} associated to $V$. 
			\item 	 $\fA_0=(\scrU/	\rN^1_\L \scrU)_0\o_{\scrU_0} \A\o_{\scrU_0} (\scrU/	\rN^1_\sR \scrU)_{0}\cong \A$ as associative algebras, and $\fA_{i,-j}$ is a $(\fA_{i},\fA_j)$-bimodule under $\star$. 
		\end{enumerate}	
	\end{df}

	
	\begin{df}\label{df:strongunit}
		Let $d\geq0$. An element $\scrI_d\in\fA_d$ is called a {\bf strong identity} if
		\begin{equation}\label{eq:strongidentity}
			\scrI_d\star\mathfrak a=\mathfrak a\quad\mathrm{and}\quad
			\mathfrak b\star\scrI_d=\mathfrak b,\qquad
			\mathfrak a\in\fA_{d,0},\quad\mathfrak b\in\fA_{0,-d}.
		\end{equation}
		We say that $V$, or its enveloping algebra $\scrU$, satisfies the
		{\bf strong identity condition} (SIC) if $\fA_d$ admits a strong
		identity for every $d\geq0$.
	\end{df}
	
	
	
	\section{A criterion for strong identities}\label{sec:mta}
	
	\subsection{Generalized Verma modules and coinduced modules}\label{subsec:induced}
	
	In view of	\eqref{eq:PhiL} and \eqref{eq:PhiR}, 
	the generalized Verma modules $\Phi^\L(\A)$ and $\Phi^\sR(\A)$, are a $(\scrU,\A)$-bimodule and an
	$(\A,\scrU)$-bimodule, respectively.  By Definition~\ref{df:mta}, these bimodules can be identified with the corresponding homogeneous subspaces of  the mode transition algebra:
	\begin{equation}\label{eq:PhiLandPhiR}
		\Phi^\L(\A)_{d}\cong\fA_{d,0},\qquad \Phi^\sR(\A)_{-d}\cong\fA_{0,-d},\qquad       \fA_{n,-m}\cong \Phi^\L(\A)_{n}\o_\A \Phi^\sR(\A)_{-m}.
	\end{equation}
	For a left
	$\A$-module $S$ and a right $\A$-module $S'$, we have
	\begin{equation}\label{eq:PhiLSPhiRSidentification}
		\Phi^\L(S)\cong \Phi^\L(\A)\o_\A S,\qquad \Phi^\sR(S')\cong S'\o_\A \Phi^\sR(\A).
	\end{equation}
	They can also  be viewed as left and right {\bf induced} $V$-modules from left and right $\A$-modules,  respectively. 
	
	We introduce the following coinduced module in addition to the induced module \eqref{eq:PhiL}. Note that $\Phi^\sR(\A)_{-d}$ is a natural left $\A$-module,  $\Phi^\L(\A)_{d}$ is a natural right $\A$-module. 
	\begin{definition}\label{df:coind}
		For a left $\A$-module $S$, define the {\bf coinduced module}
		\begin{equation}\label{eq:coind-action}
			\Coind(S)=\bigoplus_{d=0}^\infty \Coind(S)_{d},\qquad
			\Coind(S)_{d}=\Hom_\A(\Phi^\sR(\A)_{-d},S),
		\end{equation}
		where $\Hom_\A$ denotes left $\A$-module homomorphisms.
		
		For a right $\A$-module $S'$, we define the {\bf right coinduced module}
		\begin{equation}\label{eq:right-coind-action}
			\Coind'(S')=\bigoplus_{d=0}^\infty \Coind'(S')_{-d},\qquad
			\Coind'(S')_{-d}=\Hom_{\A^{\mathrm{op}}}(\Phi^\L(\A)_{d},S'),
		\end{equation}
		where $\Hom_{\A^{\mathrm {op}}}$ denotes the right $\A$-module homomorphisms. 
	\end{definition}
	
	\begin{notation}
		Let $B$ be an algebra and let $P=\bigoplus_{d\geq0}P_{-d}$ be a graded left $B$-module. Denote by $P^{\vee_B}$ its graded dual, with $(P^{\vee_B})_d=\Hom_B(P_{-d},B)$ for $d\geq0$. In particular, by \eqref{eq:coind-action},
		\begin{equation}\label{eq:graded-Zhu-dual}
			\Phi^\sR(\A)^{\vee_\A}=\Coind(\A),\qquad
			\Phi^\sR(\A)^{\vee_\A}_d=\Hom_\A(\Phi^\sR(\A)_{-d},\A).
		\end{equation}
		In \cite[(8)--(9)]{DGK24}, $(S_0^i)^\vee$ is the $\C$-linear dual of the left $\A$-module $S_0^i$, and the right induced module in (9) is $\Phi^\sR((S_0^i)^\vee)$. Here we take the graded $\A$-valued dual of $\Phi^\sR(\A)$, which was denoted by $\Phi^\sR(\A)^{\A\mid\dagger}$ in the notation of \cite[Definition~2.25]{GL26}.
	\end{notation}
	The proof of following Lemma is straightforward, we omit the details. 
	\begin{lemma}\label{lm:coind-actions}
		Let $S$ be a left $\A$-module and $S'$ a right $\A$-module.
		\begin{enumerate}[label=(\alph*)]
			\item $\Coind(S)$ is an admissible $V$-module. For $u\in\scrU_r$ and $f\in\Coind(S)_d$, the left $\scrU$-action is given by
			\begin{equation}\label{eq:CoindUaction}
				(u.f)(y)=f(y\cdot u),\qquad y\in\Phi^\sR(\A)_{-d-r}.
			\end{equation}
			In particular, $u.f\in\Coind(S)_{d+r}$, and the vertex operator is given by $$Y_{\Coind(S)}(a,z)=\sum_{n\in\Z}a_{[n]}z^{-n-1},\quad \mathrm {with}\quad a_{[n]}\in \scrU_{\deg (a_{[n]})}.$$
			\item $\Coind'(S')$ is an exhaustive right $\scrU$-module \eqref{eq:defcontinuousdiscrete}. For $u\in\scrU_r$ and $g\in\Coind'(S')_{-d}$, the right $\scrU$-action is given by
			\begin{equation}\label{eq:Coindrightaction}
				(g.u)(x)=g(u\cdot x),\qquad x\in\Phi^\L(\A)_{d-r}.
			\end{equation}
			In particular, $g.u\in\Coind'(S')_{-d+r}$.
		\end{enumerate}
	\end{lemma}
	
	Next, we show that the induction and coinduction functors are left and right adjoint, respectively, to the degree-zero functor $M\mapsto M(0)$ in the categories with grading-preserving morphisms.
	For $M,W\in\Adm(V)$, denote by
	\[
	\Hom_V^{\mathrm{gr}}(M,W)
	=\{f\in\Hom_V(M,W):f(M(d))\ssq W(d),\ \forall d\geq0\}.
	\]
	For nonpositively graded exhaustive right $\scrU$-modules $M'$ and $W'$, let
	\[
	\Hom_{\scrU^{\mathrm{op}}}^{\mathrm{gr}}(M',W')
	=\{f\in\Hom_{\scrU^{\mathrm{op}}}(M',W'):f(M'(-d))\ssq W'(-d),\ \forall d\geq0\}.
	\]
	Also note that  we have canonical identifications: 
	\begin{equation}\label{eq:Coindbottom}
		\Coind(S)_{0}=\Hom_\A(\A,S)\cong S,\qquad
		\Coind'(S')_{0}=\Hom_{\A^{\mathrm{op}}}(\A,S')\cong S',
	\end{equation}
	by evaluating $\A$-homomorphisms at $1_\A$. 
	\begin{lemma}
		For a left $\A$-module $S$ and $M\in\Adm(V)$, there are natural isomorphisms
		\begin{align}
			\Hom_V^{\mathrm{gr}}(\Phi^\L(S),M)
			&\cong\Hom_\A(S,M(0)),\label{eq:indhom}\\
			\Hom_V^{\mathrm{gr}}(M,\Coind(S))
			&\cong\Hom_\A(M(0),S).\label{eq:coindhom}
		\end{align}
		For a right $\A$-module $S'$ and a graded exhaustive right
		$\scrU$-module $M'=\bigoplus_{d=0}^\infty M'(-d)$, there are natural isomorphisms
		\begin{align}
			\Hom_{\scrU^{\mathrm{op}}}^{\mathrm{gr}}(\Phi^\sR(S'),M')
			&\cong\Hom_{\A^{\mathrm{op}}}(S',M'(0)),\label{eq:right-indhom}\\
			\Hom_{\scrU^{\mathrm{op}}}^{\mathrm{gr}}(M',\Coind'(S'))
			&\cong\Hom_{\A^{\mathrm{op}}}(M'(0),S').\label{eq:right-coindhom}
		\end{align}
	\end{lemma}
	\begin{proof}
		The induction adjunctions \eqref{eq:indhom} and \eqref{eq:right-indhom} follow from the universal properties of $\Phi^\L$ and $\Phi^\sR$,
		with $\Phi^\L(S)_{0}=S$ and $\Phi^\sR(S')_{0}=S'$.
		For coinduction, note that
		under the identifications \eqref{eq:Coindbottom}, the maps in \eqref{eq:coindhom} and
		\eqref{eq:right-coindhom} are restriction to degree zero.
		Given $g\in\Hom_\A(M(0),S)$, its inverse image is the map $\tilde g:M\to\Coind(S)$ defined by
		\[
		\bigl\<\tilde g(m),[b]\o\al\bigr\>
		=[b].g(\al m),\qquad m\in M(d),\quad \al\in\scrU_{-d},\quad [b]\in\A.
		\]
		Here $[b]\o\al$ denotes the corresponding element of
		$\Phi^\sR(\A)_{-d}=\A\o_{\scrU_0}(\scrU/\rN^1_\sR\scrU)_{-d}$, and $\al m\in M(0)$.
		Similarly, given $g'\in\Hom_{\A^{\mathrm{op}}}(M'(0),S')$, define
		$\tilde{g'}:M'\to\Coind'(S')$ by
		\[
		\bigl\<\tilde{g'}(m'),\al\o[b]\bigr\>
		=g'(m'\al)\cdot[b],\qquad m'\in M'(-d),\quad \al\in\scrU_d,\quad [b]\in\A.
		\]
		Here $\al\o[b]\in\Phi^\L(\A)_{d}=(\scrU/\rN^1_\L\scrU)_d\o_{\scrU_0}\A$,
		and $m'\al\in M'(0)$. It is clear that $\tilde{g'}$ is well-defined and its restriction to the bottom degree is $g'$. 
	\end{proof}
	
	\begin{definition}\label{df:can}
		Applying the canonical isomorphism \eqref{eq:coindhom} to $M=\Phi^\L(S)$ with $M(0)=S$ and the isomorphism \eqref{eq:right-coindhom} to
		$M'=\Phi^\sR(S')$ with $M'(0)=S'$, we obtain
		\begin{align*}
			\Hom_\A(S,S)
			&\cong\Hom_V^{\mathrm{gr}}(\Phi^\L(S),\Coind(S)),
			&\Id_S&\mapsto\mathrm{can}_S,\\
			\Hom_{\A^{\mathrm{op}}}(S',S')
			&\cong\Hom_{\scrU^{\mathrm{op}}}^{\mathrm{gr}}(\Phi^\sR(S'),\Coind'(S')),
			&\Id_{S'}&\mapsto\mathrm{can}'_{S'}.
		\end{align*}
		Note that the contraction map \eqref{eq:star} that defines the product of mode transition algebra gives rise to a well-defined homomorphism of $\A-\A$-bimodules  
		\begin{equation}\label{eq:RealStar}
			\star: \Phi^\sR(\A)_{-d}\otimes \Phi^\L(\A)_d\to \A,\quad (y,\al)\mapsto y\star \al.
		\end{equation}
		
		The corresponding {\bf canonical maps} are given as follows
		\begin{align*}
			&	\can_S:\Phi^\L(S)\ra\Coind(S),
			&\al\o s&\mapsto\bigl(y\mapsto( y\star \al). s\bigr),\\
			&	\can'_{S'}:\Phi^\sR(S')\ra\Coind'(S'),
			&s'\o \b&\mapsto\bigl(x\mapsto s'.(\b\star x)\bigr),
		\end{align*}
		where $\al,x\in \Phi^\L(\A)_{d}$ and $\b,y\in \Phi^\sR(\A)_{-d}$ for all $d\geq 0$. We use the identification \eqref{eq:PhiLSPhiRSidentification} for $\Phi^\L(S)$ and $\Phi^\sR(S')$.  
	\end{definition}
	
	The maps $\can_S$ and $\can'_{S'}$ are the unique grading-preserving $\scrU$-module homomorphisms on the respective sides whose restrictions to degree zero are $\Id_S$ and $\Id_{S'}$. By \eqref{eq:coind-action} and \eqref{eq:right-coind-action}, their homogeneous components are
	\begin{align*}
		\can_S(d):\Phi^\L(S)_d&\to\Hom_\A(\Phi^\sR(\A)_{-d},S),
		&\al\o s&\mapsto\bigl(y\mapsto(y\star\al).s\bigr),\\
		\can'_{S'}(-d):\Phi^\sR(S')_{-d}&\to\Hom_{\A^{\mathrm{op}}}(\Phi^\L(\A)_d,S'),
		&s'\o\b&\mapsto\bigl(x\mapsto s'.(\b\star x)\bigr).
	\end{align*}
	In particular, by the identification \eqref{eq:Coindbottom}, we have 
	\begin{equation}\label{eq:can0id}
		\can_S(0)=\Id_S: S\to \Hom_\A(\A,S)\cong S,\quad \can'_{S'}(0)=\Id_{S'}:S'\to \Hom_{\A^{\mathrm{op}}}(\A,S')\cong S'.
	\end{equation}

	


	\subsection{A criterion for strong identities }

	For $S=S'=\A$, denote the degree-$d$ component of $\mathrm{can}_\A$ and the degree-$(-d)$ component of $\mathrm{can}'_\A$ by
	\begin{align}
		\Theta_d&:\Phi^\L(\A)_{d}\ra\Phi^\sR(\A)^{\vee_\A}_d, &\Theta_d(y)(x)=x\star y \in \A,\label{eq:thetad}\\
		\Theta'_d&:\Phi^\sR(\A)_{-d}\ra\Hom_{\A^{\mathrm{op}}}(\Phi^\L(\A)_{d},\A),& \Theta'_d(x)(y)=x\star y\in \A. \label{eq:thetad'}
	\end{align}
	Note that these pairing maps are distinct from the contragredient anti-involution $\theta$ in \eqref{eq:involution}. The following is our main theorem in this Section.
	
	\begin{theorem}\label{thm:crit}
		For each  integer $d\geq 0$ the following are equivalent.
		\begin{enumerate}[label=(\alph*)]
			\item $\fA_d\simeq \Phi^\L(\A)_{d}\o_\A \Phi^\sR(\A)_{-d}$ has a strong identity $\scrI_d$.
			\item The map $\mathrm{can}_S$ is bijective in degree $d$, and the map $\mathrm{can}'_{S'}$ is bijective in degree $-d$, for all left and right $\A$-modules $S$ and $S'$, respectively.
			\item $\Phi^\L(\A)_{d}$ is a finitely generated projective right $\A$-module and $\Theta'_d $ \eqref{eq:thetad'} 
			is bijective.
		\end{enumerate}
		In this case, the natural contraction pairing $\Phi^\sR(\A)_{-d}\times \Phi^\L(\A)_{d}\to \A, \ (x,y)\mapsto x\star y$ is perfect, and so $\fA_d=\Phi^\L(\A)_d\otimes_{\A} \Phi^\sR(\A)_{-d}\cong \End_{\A^{\mathrm{op}}}(\Phi^\L(\A)_{d})$ \eqref{eq:PhiLandPhiR}.
	\end{theorem}
	\begin{proof}
		$(a)\implies (b)$. Write $\scrI_d=\sum x_i\o y_i\in \Phi^\L(\A)_{d}\o_\A \Phi^\sR(\A)_{-d}$. 	Then by  Definition~\ref{df:strongunit}, 
		\begin{equation}\label{eq:sicintheproof}
			\scrI_d\star x=\sum_ix_i( y_i\star x)=x,\quad \mathrm{ and}\quad 
			y\star \scrI_d=	\sum_i( y\star x_i) y_i=y
		\end{equation} for all $x\in \Phi^\L(\A)_{d}$ and $y\in \Phi^\sR(\A)_{-d}$. 
		By Definition~\ref{df:can}, we  write 
		$\can_S=\bigoplus_{d=0}^\infty \can_S(d)$,
		\begin{equation}\label{eq:cans(d)}
			\begin{aligned}
				\can_S(d):\Phi^\L(\A)_{d}\o_\A S&\to \Hom_\A \left(\Phi^\sR(\A)_{-d},S\right),\\
				\al\o s&\mapsto (y\mapsto (y\star \al)s). 
			\end{aligned}
		\end{equation}
		With $x_i,y_i$ in the definition of strong identity $\scrI_d$, consider the map 
		\begin{align*}
			\varphi_S(d): \Hom_\A \left(\Phi^\sR(\A)_{-d},S\right)\to \Phi^\L(\A)_{d}\o_\A S,\quad f\mapsto \sum_ix_i\o f(y_i). 
		\end{align*}
		Then it follows from \eqref{eq:sicintheproof} that 
		\begin{align*}
			&\left(\varphi_S(d)\circ \can_S(d)\right)(\al\o s)=\sum_i x_i\o \can_S(d)(\al\o  s) (y_i)\\
			&=\sum_i x_i\o (y_i\star \al).s=\sum_i x_i.(y_i\star \al)\o s=\al\o s,
		\end{align*}
		since $y_i\star \al\in \A$ for all $i$ and the tensor product is over $\A$. Similarly, we can show $\can_S(d)\circ \varphi_S(d)=\Id$. This shows $\can_S$ is bijective in degree $d$. The right version $\can'_{S'}$ is similar, we omit the details.  
		
		$(b)\implies (a)$. Applying \eqref{eq:cans(d)} to the left $\A$-module  $S=\Phi^\sR(\A)_{-d}$ yields a bijective map
		\[
		\can_{\Phi^\sR(\A)_{-d}}(d): \fA_{d}\simeq \Phi^\L(\A)_{d}\o_\A \Phi^\sR(\A)_{-d}\to \Hom_\A\left(\Phi^\sR(\A)_{-d},\Phi^\sR(\A)_{-d}\right).
		\]
		Let $\scrI_d=\sum x_i\o y_i\in \fA_d$ map to $\Id_{\Phi^\sR(\A)_{-d}}$ under the map above. Then, for any $x\in \Phi^\sR(\A)_{-d}$, it follows from \eqref{eq:cans(d)} that $\scrI_d$ is an right identity with respect to $\star$ \eqref{eq:strongidentity}: 
		\begin{equation}\label{eq:canIdx}
			x=	\can_{\Phi^\sR(\A)_{-d}}(d)(\scrI_d)(x)=\sum_i (x\star x_i)y_i=x\star \scrI_d.
		\end{equation}
		On the other hand, let $y\in \Phi^\L(\A)_{d}$, then by \eqref{eq:canIdx} and the definition of $\Theta_d$ \eqref{eq:thetad}, we have 
		\begin{align*}
			\Theta_d\left(\sum_i x_i (y_i\star y)\right)(x)&=x\star \left(\sum_i x_i(y_i \star y)\right)=\sum_i (x\star x_i)\cdot (y_i\star y)\\
			&=\sum_i  ((x\star x_i)y_i\star y)=x\star y=\Theta_d(y)(x),
		\end{align*}
		for all $x\in \Phi^\sR(\A)_{-d}$. Since $\Theta_d=\can_\A(d)$ is also bijective by the assumption of $(b)$, we have $\scrI_d\star y=\sum_i x_i(y_i\star y)=y$. i.e., $\scrI_d$ is a left identity with respect to $\star$ \eqref{eq:strongidentity}. This shows $\scrI_d\in \fA_d$ is the strong identity. 
		
		$(a)\implies (c)$. Let $\scrI_d=\sum_{i=1}^m x_i\o y_i\in \fA_d$ be the strong identity. Then by \eqref{eq:strongidentity}, for any $y\in \Phi^\L(\A)_{d}$, we have $y=\sum_{i=1}^m x_i(y_i\star y)$. Then the projection map $p: \A^{\oplus m}\to \Phi^\L(\A)_{d},$ $(a_i)_{i=1}^m\mapsto \sum_{i=1}^m x_i a_i$ has a section
		\[
		s: \Phi^\L(\A)_{d}\to \A^{\oplus m},\quad y\mapsto (y_i\star y)_{i=1}^m,
		\]
		with $p\circ s=\Id_{\Phi^\L(\A)_{d}}$. Hence $\Phi^\L(\A)_{d}$ is a finitely generated projective right $\A$-module. The bijectivity of $\Theta_d'$ follows from $(b)$ and the fact that $(a)\implies (b)$. 
		
		$(c)\implies (a)$. Assume $\Phi^\L(\A)_{d}$ is a direct summand of $\A^m$ for some $m\geq 1$. Then we have 
		\[
		\Phi^\L(\A)_{d}\xhookrightarrow{\iota} \A^m  \xrightarrow{p}\Phi^\L(\A)_{d},\quad p\circ \iota=\Id_{\Phi^\L(\A)_{d}}.
		\]
		Let, $e_i\in \A^m$ be the $i$-th basis element, $\epsilon_i:\A^m\to \A$ be the $i$-th coordinate map, $\varphi_i=\epsilon_i\circ \iota: \Phi^\L(\A)_{d}\to \A$, and let $x_i=p(e_i)\in \Phi^\L(\A)_{d}$ for $1\leq i\leq m$. Then, for any element $y$ in the right $\A$-module $ \Phi^\L(\A)_{d}$, we have $\iota(y)=\sum_i e_i \epsilon_i(\iota(y))=\sum_i e_i\varphi_i(y)$. Moreover, since $\Theta_d'$ is bijective, we have $ \Theta_d'^{-1}(\varphi_i)\in \Phi^\sR(\A)_{-d}$ and $\varphi_i(y)= \Theta_d'^{-1}(\varphi_i)\star y$, in view of \eqref{eq:thetad'}. Let 
		$\scrI_d=\sum x_i\o\Theta_d'^{-1}(\varphi_i)$. Then 
		\[
		y=p(\iota(y))=\sum_i x_i\varphi_i(y)=\sum_i \left(x_i\o \Theta_d'^{-1}(\varphi_i)\right)\star y=\scrI_d\star y.
		\]
		Finally, let $x\in \Phi^\sR(\A)_{-d}$ and $y\in \Phi^\L(\A)_{d}$. Since the contraction product $\star$ is associative \cite[Section 3.2]{DGK25} and $\scrI_d$ is the left identity, we have 
		\[
		\Theta_d'(x\star \scrI_d)(y)=(x\star \scrI_d)\star y=x\star (\scrI_d\star y)=x\star y=\Theta_d'(x)(y).
		\]
		Moreover, $\Theta'_d$ is bijective by assumption. Hence $x\star \scrI_d=x$. 
	\end{proof}
	
	\begin{remark}
		The implication $(c)\implies(a)$ is the degree-$d$ argument in the proof of \cite[Theorem~7.4, Eq.~(7.6)]{GL26}, which uses the graded-dual identification of Lemma~7.3 under the corresponding Morita-type hypothesis. 
		On the other hand, the equivalence of $(a)$ and $(b)$ in the following theorem gives a degreewise analogue of the equivalence of $(b)$ and $(c)$ in
		\cite[Theorem~4.0.10]{DGK24}, without assuming that $\A$ is semisimple.
	\end{remark}
	
	Recall that for any left $\A$-module $S$, there exists a unique maximal graded submodule $J_S\subset \Phi^\L(S)$, which does not intersect the bottom degree $S=\Phi^\L(S)_{0}$. Let 
	\[
	L(S)=\Phi^\L(S)/J_S\in \Adm(V).
	\] 
	Then $L(S)$ is an irreducible $V$-module if $S$ is an irreudicble $\A$-module,
	see \cite[Section 6]{DLM98}. 
	The following corollary is an immediate consequence, see also \cite[Theorems 4.12, 6.2]{GL26}.
	Part~(b) also follows from \cite[Theorem~2.0.4 and Corollary~2.0.5]{DGK24}.
	\begin{corollary}\label{cor:simple}
		Suppose $\scrU$ satisfies the strong identity condition. Then 
		\begin{enumerate}[label=(\alph*)]
			\item For every $S\in \Mod(\A)$, we have $\Phi^\L(S)\cong L(S)\cong \Coind(S)$,	and the functor $S\mapsto\Phi^\L(S)$ is exact.
			\item Every admissible module $M\in \Adm(V)$ generated by its lowest degree $M(0)$ is $\Phi^\L(M(0))$. If $S\in \Mod(\A)$ is simple,
			$\Phi^\L(S)$ is simple.
			\item If the VOA $V$ is of CFT type, then $V$ is a simple VOA.
		\end{enumerate}
	\end{corollary}	
	\begin{proof}
		$(a).$ By Theorem~\ref{thm:crit} $(b)$, $\can_S: \Phi^\L(S)\to \Coind(S)$ is an isomorphism. Now we prove $J_S=0$. Since $J_S$ is graded with respect to the grading of $\Phi^\L(S)$, suppose there exists $0\neq u\in J_S\cap \Phi^\L(S)_{d}$ for some $d\geq 1$. Let $\scrI_d=\sum_i x_i\o y_i$, with $x_i\in \Phi^\L(\A)_{d}$ and $y_i\in \Phi^\sR(\A)_{-d}=\A\o_{\scrU_0} (\scrU/\mathsf N^1_\sR\scrU)_{-d}$. Then by Lemma~\ref{lm:star}, we have 
		$y_i\star u\in J_S\cap \Phi^\L(S)_{0}=J_S\cap S=0$.
		It follows from \eqref{eq:strongidentity} that 
		\[
		u=\scrI_d\star u=\sum_i x_i (y_i\star u)=0,
		\]
		which is a contradiction. Hence $\Phi^\L(S)\cong L(S)$. By Theorem~\ref{thm:crit}~(c), $\Phi^\L(\A)_d$ is a projective right $\A$-module for each $d$. Thus $\Phi^\L(S)_d\cong\Phi^\L(\A)_d\o_\A S$ is exact as a functor of $S$, and so is $\Phi^\L$. 
		
		$(b).$ If $M$ is generated by $M(0)$, then it is a quotient module over $\Phi^\L(M(0))$, which has no nonzero graded submodule intersecting $M(0)$ trivially. Hence $M=\Phi^\L(M(0))$. If $S$ is a simple $\A$-module, then $\Phi^\L(S)=L(S)$ is a simple admissible $V$-module. $(c)$ follows from $(b)$. 
	\end{proof}


	

	\section{The strong identity condition for admissible affine vertex algebras}\label{sec:admissible}
	
	Let $V=L_k(\g)$, where $k$ is admissible. We prove that $V$ satisfies the strong identity condition.
	By Theorem~\ref{thm:crit}(c), it suffices to prove that $\Phi^\L(\A)_{d}$ is a finitely generated
	projective right $\A$-module and that $\Theta'_d$ is bijective. We use the Bernstein--Gelfand
	equivalence to prove these statements on each block of $\A$.
	
	\subsection{Affine VOAs at admissible levels}\label{subsec:admissible}\label{subsec:admissible-affine}
	
	We follow the notation of \cite[Section~2.4]{AL26}. Let $\g$ be a finite-dimensional simple
	Lie algebra over $\C$, with invariant bilinear form $(\cdot|\cdot)$ normalized so that $(\theta|\theta)=2$. Denote its Coxeter number, dual Coxeter number and lacing
	number by $h$, $h^\vee$ and $r^\vee$, respectively. Fix a triangular decomposition
	$\g=\n_-\op\h\op\n_+$, with root system $\Delta$ and positive roots $\Delta_+$.
	Let $W$ be the Weyl group with longest element $w_0$, $P$ the weight lattice and $P_+$
	the dominant integral weights. Let $\rho=\frac{1}{2}\sum_{\al\in\Delta_+}\al$.


	The shifted action of $W$ on $\h^\ast$ is $W\times \h^\ast\to \h^\ast,\ (w,\la)\mapsto w\circ \la$, where
	\[
	w\circ\la=w(\la+\rho)-\rho.
	\]
	
	Let $\Ocat$ be the Bernstein--Gelfand--Gelfand category of
	finitely generated $U(\g)$-modules on which $\h$ acts
	semisimply and $\n_+$ acts locally finitely, and let $M(\la)$ be
	the Verma module of highest weight $\la$, with simple quotient $L(\la)$ \cite{Hum2,Hum08}. Denote the centre
	of $U(\g)$ by $Z(\g)$ and the central character of $L(\la)$ by $\gamma_\la:Z(\g)\to\C$. Let
	\begin{equation}\label{eq:mlambda}
		\mathfrak m_\la=\ker\gamma_\la=\Ann_{Z(\g)}M(\la)\lhd Z(\g).
	\end{equation}
	
	\begin{definition}\label{df:dominantregular}
		For $\nu\in\h^*$, define the {\bf integral root system} and its positive system by
		\[
		\Delta(\nu)=\{\al\in\Delta:\<\nu+\rho,\al^\vee\>\in\Z\},
		\qquad \Delta(\nu)_+=\Delta(\nu)\cap\Delta_+.
		\]
		The {\bf integral Weyl group} $W(\nu)$ is generated by $s_\al$, $\al\in\Delta(\nu)$.
		Both $\Delta(\nu)$ and $W(\nu)$ are unchanged when an integral weight is added to $\nu$.
		We call $\nu$ {\bf dominant} if $\<\nu+\rho,\al^\vee\>\notin\Z_{<0}$ for all
		$\al\in\Delta_+$, and {\bf dominant regular} if
		$\<\nu+\rho,\al^\vee\>\in\Z_{>0}$ for all $\al\in\Delta(\nu)_+$.
	\end{definition}
	We need the following properties of weights under the shifted Weyl group action; see \cite[Section~1.8]{Hum08}. 
	\begin{lemma}\label{lm:integral-weyl-orbits}
		Let $\nu\in\h^*$. A weight $\xi\in\nu+P$ is called {\bf regular} for the shifted action of $W(\nu)$ if $\<\xi+\rho,\al^\vee\>\neq0$ for every $\al\in\Delta(\nu)$, and {\bf singular} otherwise. Then the following hold.
		\begin{enumerate}[label=(\alph*)]
			\item The shifted action of $W(\nu)$ preserves $\nu+P$. For every $\xi\in\nu+P$, we have $\Delta(\xi)=\Delta(\nu)$ and $W(\xi)=W(\nu)$.
			\item The shifted action preserves regularity. The stabilizer of $\xi\in\nu+P$ is generated by the reflections $s_\al$ with $\al\in\Delta(\nu)$ and $\<\xi+\rho,\al^\vee\>=0$. In particular, $\xi$ is regular if and only if its stabilizer is trivial.
			\item For every $\xi\in\nu+P$, the orbit $W(\nu)\circ\xi$ contains
			a unique dominant weight $\mu$, characterized by
			$\<\mu+\rho,\al^\vee\>\in\Z_{\geq0}$ for all
			$\al\in\Delta(\nu)_+$. If $\xi$ is regular, then $\mu$ is
			dominant regular.
		\end{enumerate}
	\end{lemma}
	
Recall that the affine Lie algebra $\hat{\g}=\g\o\C[t,t^{-1}]\op\C K$ has induced module
	\[
	V^k(\g)=U(\hat{\g})\o_{U(\g[t]\op\C K)}\C \vac,
	\]
	where $\g[t]$ acts zero on $\C \vac$ and $K$ acts as $k\cdot \Id$. It is a vertex algebra called the {\bf universal affine vertex algebra}.
	
$	V^k(\g)$ is generated by $Y(a(-1)\vac,z)=\sum_{n\in\Z}a(n)z^{-n-1}$, with $a\in \g$ and $a(n)=a\o t^n\in \hat {\g}$.
If $k\neq-h^\vee$, then $V^k(\g)$ is a vertex operator algebra equipped with $\omega$ given by the Sugawara construction \cite{FZ92}.
Moreover, for $k\neq-h^\vee$, the $\hat{\g}$-module $V^k(\g)$ has a unique simple quotient $\hat{\g}$-module $L_k(\g)$, which is a simple CFT-type VOA \cite{FZ92,FBZ04}.

	Let $\hat\h=\h\op\C K$.  For the affine algebra with the degree derivation adjoined,
	let $\Lambda_0$ be the fundamental affine weight and $\delta$ the imaginary root.
	Write $\hat\la=\la+k\Lambda_0$ and $\hat\rho=\rho+h^\vee\Lambda_0$.
	The extended affine Weyl group is $\Wb=W\ltimes\check P$, where $\check P$ is the
	coweight lattice. The real roots and positive real roots are
	\begin{align*}
		\hat\Delta^{\mathrm{re}}
		&=\{\al+n\delta:\al\in\Delta,\ n\in\Z\},\\
		\hat\Delta^{\mathrm{re}}_+
		&=\{\al+n\delta:\al\in\Delta_+,\ n\in\Z_{\geq0}\}
		\cup\{-\al+n\delta:\al\in\Delta_+,\ n\in\Z_{\geq1}\}.
	\end{align*}
	Define the {\bf integral root system} of $\hat\la$ by
	\[
	\hat\Delta(\hat\la)
	=\{\b\in\hat\Delta^{\mathrm{re}}:\<\hat\la+\hat\rho,\b^\vee\>\in\Z\}.
	\]
	The weight $\hat\la$ is {\bf admissible} if
	$\Q\hat\Delta(\hat\la)=\Q\hat\Delta^{\mathrm{re}}$ and
	$\<\hat\la+\hat\rho,\b^\vee\>\notin\Z_{\leq0}$ for every
	$\b\in\hat\Delta^{\mathrm{re}}_+$ \cite{KW88,KW89}.
	A level $k$ is called {\bf admissible} if $k\Lambda_0$ is admissible. Equivalently,
	\begin{equation}\label{eq:admissible-level}
		k+h^\vee=\frac{p}{q},\qquad
		p,q\in\Z_{>0},\qquad \gcd(p,q)=1,\qquad
		p\geq
		\begin{cases}
			h^\vee&\text{if }\gcd(q,r^\vee)=1,\\
			h&\text{if }\gcd(q,r^\vee)>1.
		\end{cases}
	\end{equation}
	see \cite{KW89}, \cite[Proposition~3.1]{A16} and \cite[Proposition~1.1]{Kac2008}.
	The two cases are called principal and coprincipal, respectively.
	
	For an admissible level $k$, define
	\[
	\Pr\nolimits^k =\left\{\la\in\h^*:
	\begin{array}{l}
		\hat\la=\la+k\Lambda_0\text{ is admissible, and}\\
		\hat\Delta(\hat\la)=y\bigl(\hat\Delta(k\Lambda_0)\bigr)
		\text{ for some }y\in\Wb
	\end{array}\right\}.
	\]
	This set is finite \cite{KW89,A16}.
	For $\la \in\Pr^k$ and $\al\in\Delta_+$, by the admissibility, 
	\begin{equation}\label{eq:admissible-dominance}
		\<\la+\rho,\al^\vee\>
		=\<\hat\la+\hat\rho,\al^\vee\>\notin\Z_{\leq0},
	\end{equation}
	since $\al\in\hat\Delta^{\mathrm{re}}_+$ and $\Lambda_0$ vanishes on $\h$
	\cite[Section~3]{A16}. Thus $\la$ is dominant regular with respect to $\Delta(\la)$.
	
	The canonical map $x\mapsto[x(-1)\vac]$ gives the isomorphism
	$U(\g)\cong A(V^k(\g))$ \cite{FZ92}. Passing to the simple quotient gives
	\[
	\A=A(L_k(\g))\cong U(\g)/J_k,
	\]
	where $J_k$ is a two-sided ideal of $U(\g)$. On a bottom degree, the class
	$[x(-1)\vac]$ acts as $x(0)$.
	
	Let $\hat\g_+=\g\o t\C[t]$ and $\hat\n_+=\hat\g_+\op\n_+$.
	\begin{definition}\cite[Definition 3.1]{AL26}\label{df:affine-categories}
		We use the following categories.
		\begin{enumerate}[label=(\alph*)]
			\item Let $\Ocat_k$ be the category of finitely generated $\hat\g$-modules of
			level $k$ on which $L(0)$ acts locally finitely, $\hat\n_+$ acts locally
			nilpotently, and $\hat\h$ acts semisimply.
			\item Let $\Ocat_k(L_k(\g))$ be the full subcategory of
			$\Adm(L_k(\g))$ consisting of modules whose underlying $\hat\g$-modules
			belong to $\Ocat_k$.
			\item Let $\Ocat_k^{\mathrm{fin}}$ be the full subcategory of $\Mod(\A)$
			consisting of left $\A$-modules whose underlying $\g$-modules belong to
			the BGG category $\Ocat$.
		\end{enumerate}
	\end{definition}
	
	\begin{lemma}\cite[Main Theorem]{A16}.\label{lm:arakawa}\label{eq:arakawa}
		For admissible $k$, the category $\Ocat_k(L_k(\g))$ is semisimple. Its simple
		objects are the irreducible affine highest-weight modules $\hat L_k(\la)$ of
		highest weight $\hat\la$, where $\la\in\Pr^k$.
	\end{lemma}
	
	By \cite[Theorem 3.2]{AL26}, the induction functor $\Phi^\L$ and the functor
	$\Om$ restrict to an adjoint equivalence between categories 
	\begin{equation}\label{eq:AL26-equivalence}
		(\Phi^\L\dashv\Om):\Ocat_k^{\mathrm{fin}}
		\rightleftarrows\Ocat_k(L_k(\g)).
	\end{equation}
	In particular, $\Ocat_k^{\mathrm{fin}}$ is semisimple, with simple objects
	$L(\la)$, $\la\in\Pr^k$.
	
	Write $[\Pr^k]=\Pr^k/\sim$, where $\la\sim\mu$ if $\mu\in W\circ\la$. Let
	\begin{equation}\label{eq:Jlambda}
		J_\la=\Ann_{U(\g)}L(\la)\lhd U(\g),\qquad \la\in\Pr\nolimits^k.
	\end{equation}	
	The ideal $J_\la$ depends only on the equivalent class $[\la]$.  
	
	Let $\Pr^k_{\Z}=\Pr^k\cap P=\Pr^k\cap P_+$. Each class $[\la]\in[\Pr^k]$
	with $[\la]\cap\Pr^k_{\Z}\neq\emptyset$ has a unique representative in $\Pr^k_{\Z}$. By \cite[Theorem~3.4]{AvE23}, for every admissible $k$,
	\begin{equation}\label{eq:blockdec}
		\A=A(L_k(\g))\cong\prod_{[\la]\in[\Pr^k]}\A_\la
		\cong\A'\times\A'',\qquad \A_\la=U(\g)/J_\la,
	\end{equation}
	where, following \cite[Example~4.1]{AL26},
	\[
	\A'=\prod_{\la\in\Pr^k_{\Z}}\A_\la
	\cong\prod_{\la\in\Pr^k_{\Z}}\End_\C L(\la),\qquad
	\A''=\prod_{[\la]\in[\Pr^k\setminus\Pr^k_{\Z}]}\A_\la.
	\]
	The factors of $\A'$ are called {\bf ordinary blocks}, and those of $\A''$
	are called {\bf non-ordinary blocks}.
	
	\subsection{Induced and coinduced $L_k(\g)$-modules }\label{su:subsec:HC}	We recall the description of the universal enveloping algebra of the affine VOA $\scrU(L_k(\g))$ from
	\cite[Theorem~3.2]{AL26}. Let
	\[
	U_k(\hat\g)=U(\hat\g)/(K-k),\qquad \deg a(n)=-n,\ a\in \g,\ n\in \Z, 
	\]
	and let $\tilde U_k(\hat\g)$ be its degreewise completion, constructed as in
	\eqref{eq:completion}. Then by \cite[\S3.1]{FZ92} and \cite[\S4.4.3]{FBZ04}, we have 
	\[
	\scrU(V^k(\g))\cong\tilde U_k(\hat\g). 
	\]
	
	Let $N_k$ be the maximal proper ideal of $V^k(\g)$, so that
	$L_k(\g)=V^k(\g)/N_k$. Denote by $\tilde I_k\ssq\tilde U_k(\hat\g)$
	the closed two-sided ideal generated by the images of $x_{[n]}$, where
	$x\in N_k$ and $n\in\Z$. Then
	\begin{equation}\label{eq:affine-enveloping}
		\scrU=	\scrU(L_k(\g))\cong\tilde U_k(\hat\g)/\tilde I_k.
	\end{equation}
	Under these identifications, $a(n)=a\o t^n$ corresponds to
	$(a(-1)\vac)_{[n]}$ for $a\in\g$ and $n\in\Z$. In particular,
	$\scrU(L_k(\g))$ is topologically generated by the modes $a(n)$, with $\deg a(n)=-n$.
	Moreover, $\scrU$ is naturally a $U(\g)$-bimodule via left and right
	multiplication by the zero modes:
	\[
	a\cdot u=a(0)u,\qquad u\cdot a=ua(0),
	\quad a\in\g,\ u\in\scrU,
	\]
	with both actions extended to $U(\g)$. 	Since $a(0)\in\scrU_0$, each graded component $\scrU_d$ of $\scrU$ is a
	$U(\g)$-subbimodule.

	\subsubsection{Induced modules are Harish-Chandra bimodules}
	Let $X$ be a $U(\g)$-bimodule. The Lie algebra $\g$ has an adjoint action on $X$: 
	\begin{equation}\label{eq:adjoint}
		\ad: \g\to \gl(X),\quad \ad(a)(x)=a.x-x.a,\quad a\in \g,\ x\in X.
	\end{equation}

	\begin{definition} \label{df:HC}\cite{Gin09}
		A finitely generated $U(\g)$-bimodule $X$ is called a {\bf Harish-Chandra bimodule}
		if the adjoint action of $\g$ on $X$ is locally finite. i.e., for any $u\in X$, there exists a finite-dimensional subspace $Y\ssq X$ such that $u\in Y$ and $\ad(a)Y\ssq Y$ for all $a\in \g$. 
		Denote the category of such
		bimodules by $\HC$.
		
		Fix a block $[\la]\in[\Pr^k]$ of \eqref{eq:blockdec} with representative $\la\in\Pr^k$, and
		write $J=J_\la$. 	Let $\HC_\la\ssq\HC$ be the full subcategory of $U(\g)$-bimodules $X$ such that
		$X.\mathfrak m_\la=0$ \eqref{eq:mlambda}, and let $\HC_J\ssq\HC_\la$ be the full subcategory of bimodules
		satisfying $X.J_\la=0$.
	\end{definition}
	
	\begin{notation}
		Consider the  Lie subalgebras $\hat{\g}_{<0}=t^{-1}\g[t^{-1}]$ and $\hat{\g}_{>0}=t\g[t]$ of $\hat{\g}$.
		For $d\geq0$, let
		\begin{align}
			F_d&:=U\bigl(t^{-1}\g[t^{-1}]\bigr)_d=\spn\{a^1(-n_1)\ds a^r(-n_r):
			a^i\in\g,\ n_i\geq1,\ n_1+\ds+n_r=d\},\label{eq:F_d}\\
			F'_d&:=U\bigl(t\g[t]\bigr)_{-d}=\spn\{b^1(m_1)\ds b^k(m_k): b^j\in\g,\ m_j\geq 1,\ m_1+\ds +m_k=d\}.\label{eq:F'_d}
		\end{align}
		$F_d$ and $F'_d$ are finite-dimensional $\g$-modules under the adjoint action \eqref{eq:adjoint}. They are in the category $\O$ of $\g$-modules. 
		
	\end{notation}
	
	$F_d\o \A_\la=F_d\o (U(\g)/J_\la)$ \eqref{eq:blockdec} is a $U(\g)$-bimodule with the natural right $U(\g)$-multiplication action and left $U(\g)$-action induced by the tensor product $\g$-action: 
	\begin{equation}\label{eq:leftadjonFdtensorAlambda}
		a.(\al\o [x]):=(\ad (a))(\al)\o [x]+\al\o [ax],\quad a\in \g,\ \al\in F_d,\ x\in U(\g).
	\end{equation}
	
	$\A_\la\o F'_d=(U(\g)/J_\la)\o F'_d$ \eqref{eq:blockdec} is a $U(\g)$-bimodule with the natural left $U(\g)$-multiplication action and right $U(\g)$-action induced by the tensor product $\g$-action:
	\begin{equation}\label{eq:rightadjonFdtensorAlambda}
		([y]\o \b).b:=[yb]\o \b-[y]\o (\ad (b))(\b),\quad b\in \g,\ \b\in F'_d,\ y\in U(\g).
	\end{equation}
	Observe that as a right (resp. left) $\A_\la$-module, we have 
	\[
	F_d\o \A_\la\cong \A_\la^{\dim F_d}\quad \mathrm{and}\quad \A_\la\o F'_d\cong \A_\la^{\dim F'_d}. 
	\]

	\begin{lemma}\label{lm:HCbimod}
		The $U(\g)$-bimodule $F_d\o \A_\la$ is an object in $\HC_J$; and $\A_\la\o F'_d$ is an object in $\HC$. 
	\end{lemma}
	\begin{proof}
		Let $U(\g)=\bigcup_{m=0}^\infty U(\g)_{\leq m}$ be the PBW filtration, where $U(\g)_{\leq m}$ is spanned by products of elements in $\g$ of length at most $m$. Then $\ad(a) (U(\g)_{\leq m})\ssq U(\g)_{\leq m}$ for all $a\in \g$ and $m\geq 0$. 
		Let $(\A_\la)_{\leq m}$ be the image of $U(\g)_{\leq m}$ in $\A_\la=U(\g)/J_\la$, which is finite dimensional $\ad(a)$-invariant subspace for all $a\in \g$ and $m\geq 0$. We have $\A_\la=\bigcup_{m=0}^\infty (\A_\la)_{\leq m}$. 
		
		Now, it follows from \eqref{eq:adjoint} and \eqref{eq:leftadjonFdtensorAlambda} that the left adjoint action of $\g$ on $F_d\o \A_\la$ is given by 
		\begin{align*}
			\ad(a). (\al\o [x])&=a.(\al\o [x])-(\al\o [x]).a=(\ad (a))(\al)\o [x]+\al\o [ax]-\al\o [xa]\\
			&=(\ad (a))(\al)\o [x]+\al\o [(\ad(a))(x)].
		\end{align*}
		In particular, the subspace $F_d\o (\A_\la)_{\leq m}$ is finite-dimensional and $\ad(a)$-invariant, for all $a\in \g$ and $m\geq 0$. Moreover,  $F_d\o \A_\la=\bigcup_{m=0}^\infty F_d\o (\A_\la)_{\leq m}$ is a finitely generated $U(\g)$-bimodule. Hence $F_d\o \A_\la$ is a Harish-Chandra bimodule. Since $A_\la.J=(U(\g)/J_\la).J=0$ \eqref{eq:blockdec}, we have  $(F_d\o A_{\la}).J=0$ and so $F_d\o A_{\la}\in \HC_J$. 
		Using \eqref{eq:adjoint} and \eqref{eq:rightadjonFdtensorAlambda}, we can similarly prove $\A_\la\o F'_d$ belongs to $\HC$. 
	\end{proof}
	Given $[\la]\in[\Pr^k]$, in view of \eqref{eq:admgrading} and  \eqref{eq:affine-enveloping},  we have
	\begin{align*}
		\Phi^\L(\A_\la)_d&=(\scrU_d/\rN^1_\L\scrU_d)\o_{\scrU_0} \A_\la\\
		&=\spn\left\{[a^1(-n_1)\ds a^r(-n_r)]\o [x]: a^i\in\g,n_i\geq 1,n_1+\ds +n_r=d,[x]\in \A_\la \right\},
	\end{align*}
	where $[\al a(n)]=0$ in $\scrU_d/\rN^1_\L\scrU_d$ for $a\in\g$ and $n>0$. Similarly, 
	\begin{align*}
		\Phi^\sR(\A_\la)_{-d}&=\A_\la\o_{\scrU_0} (\scrU_{-d}/\rN^1_\sR\scrU_{-d})\\
		&=\spn\left\{[y]\o [b^1(m_1)\ds b^k(m_k)]: b^j\in \g,m_j\geq 1,m_1+\ds +m_k=d,[y]\in \A_\la\right\},
	\end{align*}
	where $[b(-m)\b]=0$ in $\scrU_{-d}/\rN^1_\sR\scrU_{-d}$ for $b\in \g$ and $m>0$. 
	
	We can define a left $U(\g)$-action on $\Phi^\L(\A_\la)_d$ by the same formula \eqref{eq:leftadjonFdtensorAlambda} and a right multiplication $U(\g)$-action, which makes $\Phi^\L(\A_\la)_d$  a $U(\g)$-bimodule. Moreover, there is an epimorphism of $U(\g)$-bimodules
	\begin{equation}\label{eq:piL}
		\pi^\L_d: 	F_d\o\A_\la\twoheadrightarrow \Phi^\L(\A_\la)_{d},\quad \al\o [a]\mapsto [\al]\o [a].
	\end{equation}
	Similarly, $\Phi^\sR(\A_\la)_{-d}$ is a $U(\g)$-bimodule with the natural left-multiplication action and right $U(\g)$-action induced by \eqref{eq:rightadjonFdtensorAlambda}. There is an epimorphism of $U(\g)$-bimodules 
	\begin{equation}\label{eq:piR}
		\pi^\sR_{-d}: \A_\la\o F'_d\twoheadrightarrow \Phi^\sR(\A_\la)_{-d},\quad [b]\o \b\mapsto [b]\o [\b]. 
	\end{equation}

	\begin{lemma}\label{su:lm:HC}
		With $U(\g)$-bimodule actions as above,	$\Phi^\L(\A_\la)_d$ is an
		object in $\HC_J$, $\Phi^\sR(\A_\la)_{-d}$ is an object in $\HC$. 
	\end{lemma}
	\begin{proof}
		Since $\Phi^\sR(\A_\la)_{-d}\cong (\A_\la\o F'_d)/\ker(\pi^\sR_{-d})$ by \eqref{eq:piR}, and $ \A_\la\o F'_d$ is a Harish-Chandra bimodule by Lemma~\ref{lm:HCbimod}, it is clear that the adjoint action of $\g$ on $\Phi^\sR(\A_\la)_{-d}$ is also locally finite. Hence it is an object in $\HC$.
		
		Similarly, $\Phi^\L(\A_\la)_d\cong (F_d\o \A_\la)/\ker(\pi^\L_d)$ \eqref{eq:piL} is an object in $\HC$. Furthermore,  we have $\Phi^\L(\A_\la)_d.J=0$ \eqref{eq:blockdec}, and so $\Phi^\L(\A_\la)_d$ is an object in $\HC_J$. 
	\end{proof}

	\subsubsection{Coinduced modules and the canonical isomorphism}
	Let  $\nu\in\Pr^k$, with $L(\nu)$ being a left $\A=A(L_k(\g))$-module. 
	Recall  the coinduced module \eqref{df:coind}
	$$\Coind(L(\nu))=\bigoplus_{d=0}^\infty \Coind(L(\nu))_{d}=\bigoplus_{d=0}^\infty \Hom_\A(\Phi^\sR(\A)_{-d},L(\nu)),$$
	where each homogeneous subspace $\Coind(L(\nu))_{d}$ is a left module over $\scrU_0$ via \eqref{eq:CoindUaction}. In particular, it is a module over the Lie algebra $\g$
	\[
	(a.f)(y):=(a(0).f)(y)=f(y\cdot a(0)),
	\quad a\in\g,\quad f\in\Coind(L(\nu))_d,\quad
	y\in\Phi^\sR(\A)_{-d}.
	\]
	\begin{lemma}\label{lm:conindO}
		Let  $\nu\in\Pr^k$ and $d\geq 0$. The $\g$-module $\Coind(L(\nu))_d$ is in category $\O$. 
	\end{lemma}
	\begin{proof}
		In view of \eqref{eq:piR}, we have an exact sequence of left $\A$-modules 
		\[
		\begin{tikzcd}
			\A\o F'_d\arrow[r,"\pi^\sR_{-d}"] & \Phi^\sR(\A)_{-d}\arrow[r]&0.
		\end{tikzcd}
		\]
		Applying the functor $\Hom_{\A}(-,L(\nu))$ yields an exact sequence
		\[
		\begin{tikzcd}
			0\arrow[r]& 	\Coind(L(\nu))_d
			=\Hom_\A\bigl(\Phi^\sR(\A)_{-d},L(\nu)\bigr)\arrow[r]& \Hom_\A\bigl(\A\o F'_d,L(\nu)\bigr).
		\end{tikzcd}
		\]
		Note that $\Hom_\A\bigl(\A\o F'_d,L(\nu)\bigr)\cong \Hom_\C(F'_d,L(\nu))$ as a vector space. We have a linear embedding 
		\begin{equation}\label{eq:iotad}
			\iota_d: \Coind(L(\nu))_d\hookrightarrow\Hom_\C(F'_d,L(\nu)),\quad \iota_d(f)(u)=f([1]\o [u]),
		\end{equation}
		where $f\in \Coind(L(\nu))_d$ and $u\in F'_d$. Under the canonical isomorphism of the hom-spaces, we have $f([a]\o [u])=a.\iota_d(f)(u)$, for all $a\in \g$ with $[a]\in \A=U(\g)/J_k$. 
		
		By the definition of $\g$-action of $F'_d$ \eqref{eq:rightadjonFdtensorAlambda} and the coinduced action \eqref{eq:CoindUaction}, for $a\in\g$ and $u\in F'_d$, we have
		\[
		\begin{aligned}
			\iota_d(a(0).f)(u)
			&=f\bigl(([1]\o[u])a(0)\bigr)\\
			&=f\bigl([a]\o[u]-[1]\o[(\ad(a))(u)]\bigr)\\
			&=a.\iota_d(f)(u)-\iota_d(f)\bigl((\ad(a))(u)\bigr),
		\end{aligned}
		\]
		where the right-hand-side is the usual $\g$-action on the hom space $\Hom_\C(F'_d,L(\nu))$. Hence the embedding $\iota_d$ is a $\g$-module homomorphism. 
		Moreover, since $F'_d$ is
		finite-dimensional, we have $\Hom_\C(F'_d,L(\nu))\cong (F'_d)^*\o L(\nu)$ as $\g$-modules, which is in category $\O$ since $L(\nu)\in\Ocat$. Therefore, the submodule $\Coind(L(\nu))_d$ is also in $\O$. 
	\end{proof}
	Since $\Coind(L(\nu))$ is a VOA $V=L_k(\g)$-module \eqref{eq:CoindUaction} or a left $\scrU=\scrU(L_k(\g))\cong\tilde U_k(\hat\g)/\tilde I_k$-module \eqref{eq:affine-enveloping}, it is a naturally a $\hat{\g}$-module on which $K$ acts as $k\cdot \Id$. 
	
	\begin{lemma}\label{lm:cyclicmodulesinOLkg}
		Let  $\nu\in\Pr^k$ and $d\geq 0$. Choose $0\neq f\in \Coind(L(\nu))_d$. Then the cyclic submodule $M=U(\hat{\g}).f$ is in the category $\O_k(L_k(\g))$, see Definition~\ref{df:affine-categories}.  
	\end{lemma}
	\begin{proof}
		We use the degree argument as in
		\cite[Theorem~3.2]{AL26}. Since the affine VOA $L_k(\g)$ is generated by $a(-1)\vac$ for $a\in \g$, $M$ is a $L_k(\g)$-submodule of $\Coind(L(\nu)).$ Moreover, since $f$ is homogeneous, $M$ is $\N$-graded 
		\[
		M=\bigoplus_{r=0}^\infty M(r),\quad
		M(r)=M\cap\Coind(L(\nu))_r,
		\]
		where each $M(r)$ is invariant under $L(0)$. By Lemma~\ref{lm:conindO}, $M(r)$ is in the category $\O$. Hence $\h$ acts semisimply on $M(r)$, and so $\hat{\h}=\h\op \C K$ acts semisimply on $M$.  Moreover, since $[L(0),h(0)]=0$ for all $h\in \h$, $L(0)$ preserves each finite-dimensional $\h$-weight space in $M(r)$. Hence $L(0)$ acts locally finitely on $M$. 
		
		It remains to show that $\hat\n_+$ acts locally nilpotently on $M$.
		Let $z=a(0)+y\in\hat\n_+$, where $a\in\n_+$ and $y\in t\g[t]$.
		For $r\geq0$, let $M_{\leq r}=\bigoplus_{j=0}^r M(j)$. Since $y$ has negative degree, $z$ preserves $M_{\leq r}$ and acts on
		$M_{\leq r}/M_{\leq r-1}\cong M(r)$ as $a(0)$. Since $M(r)\in \O$, the action of $a(0)$ is locally nilpotent. Then for any $v\in M_{\leq r}$, with $\bar{v}\in M_{\leq r}/M_{\leq r-1}$,  there exists a large $N $ such that $z^N \bar{v}=a(0)^N \bar{v}=\bar{0}$. i.e., $z^N.v\in M_{\leq r-1}$. By induction on $r$, it is easy to show that $z^{N'}.v=0$ for some large enough $N'$. For $v\in M_{\leq r}$ the action of $\hat\n_+$ factors on $M_{\leq r}$ through the finite-dimensional Lie algebra $\hat\n_+/t^{r+1}\g[t]$. Since each element acts locally nilpotently, the PBW theorem applied to an ordered basis gives $\dim U(\hat\n_+).v<\infty$. By Engel's theorem, all sufficiently long products of elements of $\hat\n_+$ annihilate $v$. Thus $M\in\Ocat_k(L_k(\g))$ by Definition~\ref{df:affine-categories}. 
	\end{proof}

	\begin{proposition}\label{su:lm:Psi}\label{lm:Amodules}
		For every $\nu\in\Pr^k$, the canonical map in Definition~\ref{df:can}
		\begin{equation}\label{eq:canLnu}
			\can_{L(\nu)}:\Phi^\L(L(\nu))\to \Coind(L(\nu)),\quad \al\o s\mapsto\bigl(y\mapsto( y\star \al). s\bigr)
		\end{equation}
		is an isomorphism in the category $\Adm(L_k(\g))$. Both modules are isomorphic to $\hat L_k(\nu)$.
	\end{proposition}
	\begin{proof}
		It follows from the equivalence of categories \eqref{eq:AL26-equivalence}
		that $\Phi^\L(L(\nu))\cong\hat L_k(\nu)$. Moreover, $\Coind(L(\nu))_0=L(\nu)$ \eqref{eq:Coindbottom} and  $\can_{L(\nu)}$
		restricts to $\Id_{L(\nu)}$ in the bottom degree \eqref{eq:can0id}. Hence $\can_{L(\nu)}\neq 0$. Since $\hat{L}_k(\nu)$ is an irreducible $L_k(\g)$-module, $\can_{L(\nu)}$ is injective. 
		
		To show $\can_{L(\nu)}$ is surjective, we first show that any nonzero submodule $N\leq \Coind(L(\nu))$ has nonzero intersection with its bottom degree $\Coind(L(\nu))_0=L(\nu)$ \eqref{eq:Coindbottom}. Indeed, let 
		\[
		0\neq f=\sum_{j=0}^D f_j\in N,\quad
		f_j\in\Coind(L(\nu))_j,\quad f_D\neq0.
		\]
		Since $\iota_D: \Coind(L(\nu))_D\to \Hom_\C(F'_D,L(\nu))$ \eqref{eq:iotad} is injective, there exists $u\in F'_D=U\bigl(t\g[t]\bigr)_{-D}$ such that
		$\iota_D(f_D)(u)=f_D([1]\o[u])\neq0$. Note that $u$ can be viewed as an element in $\scrU\cong \tilde U_k(\hat{\g})/\tilde{I}_k$ which has  degree $-D$. Then 
		$u.f_j=0$ for $j<D$. Therefore, by \eqref{eq:CoindUaction}, we have
		\[
		u.f=u.f_D\in\Coind(L(\nu))_0,\quad
		(u.f)([1])=f_D([1]\cdot u)=f_D([1]\o[u])\neq0,
		\]
		where $[1]\cdot u=[1]\o u\in \Phi^\sR(\A)_{-D}$. Hence $0 \neq u.f\in \Coind(L(\nu))_0\cap N$. 
		
		Finally, let $0\neq f\in \Coind(L(\nu))_d$ and let $M=U(\hat\g).f$. 
		Then $M(0)=M\cap L(\nu)$ is a nonzero $\g$-submodule of $L(\nu)$.
		Since $L(\nu)$ is simple, we have $L(\nu)=M(0)$. 
		Now	the image  $\can_{L(\nu)}(\Phi^\L(L(\nu)))$ is a $L_k(\g)$-submodule of $\Coind(L(\nu))$ generated by $L(\nu)$, so it is contained in $M$. Since $M\in \O_k(L_k(\g))$ by Lemma~\ref{lm:cyclicmodulesinOLkg}, $M$ is a semisimple $L_k(\g)$-module Lemma~\ref{lm:arakawa}. Hence there is a $L_k(\g)$-submodule
		$T\subseteq M$ such that
		\[
		M=\can_{L(\nu)}(\Phi^\L(L(\nu)))\op T.
		\]
		Since $M(0)=L(\nu)\subseteq \can_{L(\nu)}(\Phi^\L(L(\nu)))$, we have
		$T\cap L(\nu)=0$. Thus $T=0$ since otherwise it has a nonzero intersection with $L(\nu)$.  Hence $\can_{L(\nu)}$ \eqref{eq:canLnu} is surjective,
		and therefore is an isomorphism.
	\end{proof}
	We will use the isomorphism $\can _{L(\nu)}$ to show the bijectivity of $\Theta_d'$ \eqref{eq:thetad'} as in the criteria of Theorem~\ref{thm:crit} for $V=L_k(\g)$.

	\subsection{Projectivity of the right $\A$-module $\Phi^\L(\A_\la)_d$}
	Throughout this subsection, we fix  $[\la]\in[\Pr^k]$ and $d\in \Z_{\geq 0}$. 
	
	Let $V\in \O$, with a weight space decomposition $V=\bigoplus_{\mu\in \h^\ast} V_\mu$, where $V_\mu=\{ v\in V: h.v=\mu(h)v,\ \forall h\in \h\}$. Recall that the formal character of $V$ is defined by 
	\[
	\ch V=\sum_{\mu\in\mathfrak h^*}\dim(V_\mu)e^\mu. 
	\]
	See \cite[Section~22.5]{Hum2} for the finite-dimensional case and \cite[Sections~1.14--1.16]{Hum08} for modules in $\O$.
	The following properties hold for formal characters.
	\begin{enumerate}[label=(\alph*)]
		\item Formal characters are additive on short exact sequences.
		In particular, for $V\in\O$,
		\begin{equation}\label{eq:splittingofChonSES}
			\ch V=\sum_{\mu\in\h^*}[V:L(\mu)]\ch L(\mu),
		\end{equation}
		The formal characters $\ch L(\mu)$, $\mu\in\h^*$,
		are linearly independent.
		
		\item Let $E$ be a finite-dimensional $\g$-module and $V\in\O$, then 
		$	\ch(E\o V)=\ch E\cdot\ch V$, and
		$\ch E$
		is $W$-invariant:
		\[
		w(\ch E)=\ch E,\qquad w\in W,\quad w(e^\eta):=e^{w\eta}.
		\]
		\item The formal characters of Verma modules satisfy
		\[	e^\eta\ch M(\mu)=\ch M(\mu+\eta),
		\qquad \mu,\eta\in\h^*.	\]
	\end{enumerate}
	
	Recall that $F_d=U(t^{-1}\g[t^{-1}])_d$ \eqref{eq:F_d} is a finite dimensional $\g$-module with respect to the adjoint action, and $L(\la)\in \O$. We have 
	$
	F_d\o L(\la) \in \O, 
	$
	with respect to the tensor product $\g$-action \eqref{eq:leftadjonFdtensorAlambda}. Moreover, write $\ch F_d=\sum_{\eta} \dim (F_d)_\eta e^\eta$. Then it is clear that the weights $\eta$ belong to $ P$. 
	Since $\ch F_d=w(\ch F_d)$, we have 
	\begin{equation}\label{eq:FdwetaandFdeta}
		\dim(F_d)_{w\eta}=\dim(F_d)_\eta.
	\end{equation}
	
	Recall that every object in $\O$ has a finite composition series, and every simple object is isomorphic to $L(\mu)$ for some $\mu\in\h^*$ \cite[Sections~1.3 and~1.11]{Hum08}. In particular, there is a composition series
	\[
	0=V_0\subset V_1\subset\dots\subset V_r=F_d\o L(\la),
	\qquad V_i/V_{i-1}\cong L(\mu_i),
	\]
	where $\mu_i\in\h^*$ for $1\leq i\leq r$.
	\begin{lemma}\label{lm:Compofactor}
		Let $L(\mu)$ be a composition factor of $F_d\o L(\la)\in \O$. Then the highest weight $\mu$ must be dominant regular: $\<\mu+\rho,\al^\vee\>\in\Z_{>0}$ for all $\al\in\Delta(\mu)_+$, see Definition~\ref{df:dominantregular}. 
	\end{lemma}
	\begin{proof}
		By \cite[Theorem~1]{KW88}, for every dominant regular weight $\mu$, we have
		\begin{equation}\label{su:thm:Jantzen}
			\ch L(\mu)=\sum_{w\in W(\mu)}\det(w)\cdot\ch M(w\circ\mu),
		\end{equation}
		where $w\circ \mu=w(\mu+\rho)-\rho$ is the shifted action in section~\ref{subsec:admissible-affine}. It satisfies  $w\circ(\la+\eta)=w\circ\la+w\eta$.
		Since $\la\in \Pr^k$, it is dominant regular by \eqref{eq:admissible-dominance}. It follows from \eqref{eq:FdwetaandFdeta}, \eqref{su:thm:Jantzen}, and the properties of formal characters that
		\begin{align*}
			\ch(F_d\o L(\la))
			&=\ch F_d\cdot\sum_{w\in W(\la)}\det(w)\ch M(w\circ\la)\\
			&=\sum_{w\in W(\la)}\sum_\eta
			\det(w)\dim(F_d)_\eta\,\ch M(w\circ\la+\eta)\\
			&=\sum_{w\in W(\la)}\sum_{\eta} \det(w)   \dim (F_d)_{ w\eta}\ch M(w\circ \la+w\eta)\\
			&=\sum_\eta\dim(F_d)_\eta
			\sum_{w\in W(\la)}\det(w)\ch M\bigl(w\circ(\la+\eta)\bigr).
		\end{align*}
		Since the weights $\eta$ of $F_d$ are integral, we have $\<\eta,\al^\vee\>\in \Z$ for all $\al\in \Delta$. Then  
		\[
		\<\lambda+\eta+\rho,\al^\vee\>
		=\<\lambda+\rho,\al^\vee\>
		+\<\eta,\al^\vee\> \in \Z 
		\]
		if and only if $\<\lambda+\rho,\al^\vee\>\in \Z$. Hence $\Delta(\la+\eta)=\Delta(\la)$ and so
		$W(\la+\eta)=W(\la)$. 
		
		Consider the summands of $	\sum_{w\in W(\la)}\det(w)\ch M\bigl(w\circ(\la+\eta)\bigr)$. 
		If $\la+\eta$ is singular, then by Lemma~\ref{lm:integral-weyl-orbits} $(b)$, there exists a reflection $s_\al\in W(\la)$ such that $s_\al\circ(\la+\eta)=\la+\eta$. The terms indexed by $w$ and $ws_\al$ in this sum cancel with each other, since $ws_\al\circ(\la+\eta)=w\circ(\la+\eta)$ and $\det(ws_\al)=-\det(w)$.
		
		Otherwise, it follows from Lemma~\ref{lm:integral-weyl-orbits} $(b)$ and $(c)$ that the orbit $W(\la)\circ(\la+\eta)$ contains a unique dominant regular weight $\mu$. Moreover, $\mu\in\la+P$ and $W(\mu)=W(\la)$ by  Lemma~\ref{lm:integral-weyl-orbits}  $(a)$. Let $v\in W(\la)$ satisfy $\la+\eta=v\circ\mu$.  We may reindex the sum by letting $w'=wv$. Then by \eqref{su:thm:Jantzen},
		\[
		\sum_{w\in W(\la)}\det(w)\ch M\bigl(w\circ(\la+\eta)\bigr)
		=\det(v)\sum_{w\in W(\mu)}\det(w)\ch M(w\circ\mu)
		=\det(v)\ch L(\mu).
		\]
		It follows that we can write 
		\[
		\ch(F_d\o L(\la))=\sum_{\mu\ \text{dominant regular}} n_\mu \ch L(\mu),\quad n_\mu\in \Z. 
		\]
		On the other hand, it follows from \eqref{eq:splittingofChonSES} that $\ch(F_d\o L(\la))=\sum_{\nu} [F_d\o L(\la): L(\nu)]\ch L(\nu)$, where the sum is over all composition factors $L(\nu)$ of $F_d\o L(\la)$. Since characters are linearly independent, we see that every
		composition factor has dominant regular highest weight.
	\end{proof}
	
	Recall that a {\bf block} of category $\Ocat$ is the full subcategory consisting of modules whose composition factors $L(\mu)$ have highest weights in a fixed orbit $W(\xi)\circ\xi$, where $\xi\in\h^*$; see \cite[Theorem~4.9]{Hum08}. Every object $M$ in $\Ocat$ is a finite direct sum of modules belonging to distinct blocks. These summands are called the {\bf block components} of $M$. Moreover, 
	\begin{equation}\label{eq:ext}
		\Ext^1_\Ocat(L(\mu),L(\mu))=0,\quad L(\mu)\in \O,
	\end{equation} 
	see  \cite[Proposition~3.1(d)]{Hum08}. 
	
	\begin{lemma}\label{lm:SSofFdLlambda}
		The left $U(\g)$-module $F_d\o L(\la)$ is semisimple.
	\end{lemma}
	\begin{proof}
		Let $B$ be a nonzero block component of $F_d\o L(\la)$, and let $L(\mu)$ be a composition factor of $B$. By Lemma~\ref{lm:Compofactor} and the definition of blocks, $\mu$ is dominant regular and $\mu\in W(\xi)\circ\xi$. Then $\mu=w\circ\xi\in\xi+P$ for some $w\in W(\xi)=W(\mu)$, by Lemma~\ref{lm:integral-weyl-orbits} $(a)$. Therefore,
		\[
		W(\mu)\circ\mu
		=W(\xi)\circ(w\circ\xi)
		=W(\xi)\circ\xi.
		\]
		By Lemma~\ref{lm:integral-weyl-orbits} $(c)$, $W(\xi)\circ\xi$ contains a unique dominant weight, which is $\mu$ since it is dominant. Hence all composition factors of $B$ are isomorphic to the single irreducible module $L(\mu)$.
		
		To show the semisimplicity of $B$, we use induction on its length. If $B$ is irreducible, we are done. Otherwise, it contains an irreducible submodule $T$. Then $T\cong L(\mu)$, and $B/T$ has shorter length. Since the composition factors of $B/T$ are all $L(\mu)$, we have $B/T\cong L(\mu)^r$, and by \eqref{eq:ext}, 
		\[
		\Ext^1_\Ocat(B/T,T)
		\cong\bigoplus_{i=1}^r\Ext^1_\Ocat(L(\mu),L(\mu))=0.
		\]
		Then $B\cong B/T\op T\cong L(\mu)^{r+1}$. Since $F_d\o L(\la)$ is a finite direct sum of its block components,
		each of which is semisimple, it is semisimple.
	\end{proof}

	To prove the projectivity of $\Phi^\L(\A_\la)$, 	
	We invoke a theorem of Bernstein and Gelfand on Harish-Chandra bimodules. 
	Let $M$ and $Y$ be $\g$-modules. The adjoint action of $\g$ on
	$\Hom_\C(M,Y)$ is 
	\begin{equation}\label{eq:adjointforL}
		\ad(a)(f)(m)=a.f(m)-f(a.m),
		\quad a\in\g,\ f\in\Hom_\C(M,Y),\ m\in M.
	\end{equation}
	With respect to this adjoint action, we let
	\[
	\mathscr L(M,Y):=\left\{f\in \Hom_\C(M,Y): U(\g).f\ \text{is finite-dimensional under \eqref{eq:adjointforL}} \right\},
	\]
	see \cite[Kapitel 6]{Jan83}. 
	Note that $\Hom_\C(M,Y)$ is a natural $U(\g)$-bimodule with canonical actions. 
	The subspace $\mathscr L(M,Y)$ is  a $U(\g)$-subbimodule of $\Hom_\C(M,Y)$.
	
	For $X\in\HC_\la$ and $Y\in\Ocat$, define 
	\begin{equation}\label{eq:PsiXandGY}
		\Psi(X):=X\o_{U(\g)}M(\la),\qquad
		\mathscr L_\la(Y):=\mathscr L(M(\la),Y).
	\end{equation}
	Note that $\Psi(X)$ is a left $U(\g)$-module in $\O$, and $\mathscr L_\la (Y)$ is in $\HC_\la$ \eqref{eq:mlambda}, \cite[Lemma 6.2(i)]{BG80}. Then we have two functors 
	\[
	\Psi: \HC_\la\to \O,\qquad \mathscr L_\la  : \O\to \HC_\la. 
	\]
	
	\begin{lemma} \cite[Theorem 5.9, Proposition 6.3]{BG80}\label{lm:BG}
		Let $\la\in\h^*$ be dominant in the sense of
		Definition~\ref{df:dominantregular}. Then for every $X\in\HC_\la$,
		the canonical map
		\begin{equation}\label{su:thm:BG}
			X\to \mathscr L_\la(\Psi(X)),\qquad
			x\mapsto(m\mapsto x\o m),
		\end{equation}
		is a natural isomorphism of $U(\g)$-bimodules. 
		In particular, $\Psi$ is fully faithful on $\HC_\la$.
	\end{lemma}
	Recall that $\HC_J\ssq \HC_\la$ as a full subcategory, see Definition~\ref{df:HC}. 
	\begin{lemma}\label{lm:Psi-reduction}
		We have $M(\la)/J.M(\la)\cong L(\la)$. For every $X\in\HC_J$,
		there is a natural isomorphism
		$
		\Psi(X)\cong X\o_{\A_\la}L(\la).
		$
		Moreover, the $U(\g)$-bimodule $F_d\o\A_\la$ is semisimple.
	\end{lemma}
	\begin{proof}
		Since $J=J_\la$ \eqref{eq:Jlambda} annihilates $L(\la)$, the module $M(\la)/J.M(\la)$ surjects onto $L(\la)$. Then  $M(\la)/J.M(\la)$ 
		is nonzero and belongs to the semisimple category
		$\Ocat_k^{\mathrm{fin}}$, in view of  \eqref{eq:blockdec} and  \eqref{eq:AL26-equivalence}. Since $M(\la)/J.M(\la)$ is also a highest-weight $\g$-module, it is the same as $L(\la)$. 
		
		Let $X\in\HC_J$. By Definition~\ref{df:HC}, we have $X.J=0$. Hence
		\[
		\Psi(X)=X\o_{U(\g)}M(\la)
		\cong X\o_{U(\g)/J_\la}\bigl(M(\la)/J.M(\la)\bigr)
		= X\o_{\A_\la}L(\la).
		\]
		
		Now we show that $F_d\o\A_\la$ is semisimple as a
		$U(\g)$-bimodule. Recall that  $F_d\o \A_\la\in \HC_J$ by Lemma~\ref{lm:HCbimod}.	Let $F_d\o\A_\la\xrightarrow{\pi} M\to 0$ be an exact sequence	of $U(\g)$-bimodules. Then, as a quotient bimodule of $F_d\o\A_\la$, $M$ is also in the category $\HC_J$. It suffices to show this sequence splits in $\HC_J$.

		Indeed,		since the functor $\Psi=(-)\o_{U(\g)} M(\la)$ is right exact and
		$
		\Psi(F_d\o\A_\la)
		\cong (F_d\o\A_\la)\o_{\A_\la}L(\la)
		\cong F_d\o L(\la),
		$
		which is semisimple as a left $U(\g)$-module by
		Lemma~\ref{lm:SSofFdLlambda}, the following exact sequence split
		$$F_d\o L(\la)\xrightarrow{\Psi(\pi)} \Psi(M)\to 0.$$
		In other words, there exists a $U(\g)$-module homomorphism
		$s':\Psi(M)\ra F_d\o L(\la)$ such that
		$\Psi(\pi)\circ s'=\Id_{\Psi(M)}$.
		By Lemma~\ref{lm:BG}, $\Psi$ is fully faithful. Then 
		there exists a $U(\g)$-bimodule homomorphism
		$s:M\ra F_d\o\A_\la$ such that $\Psi(s)=s'$, see the following diagram
		\[
		\begin{tikzcd}
			F_d\o \A_\la \arrow[r,two heads, shift left=0.5ex, "\pi"] \arrow[d,mapsto,dashed,"\Psi"] & M\arrow[r] \arrow[d,mapsto,dashed,"\Psi"] \arrow[l,dashed,shift left=0.7ex,"s"]& 0 & \HC_J \arrow[d,"\Psi"]\\
			F_d\o L(\la)\arrow[r,two heads,shift left=0.5ex,"\Psi(\pi)"] & \Psi(M)\arrow[r]  \arrow[l,dashed,shift left=0.7ex,"s'"]& 0 & \O.
		\end{tikzcd}
		\]
		Note that $\Psi(\pi\circ s)=\Psi(\pi)\circ s'
		=\Id_{\Psi(M)}=\Psi(\Id_M)$. The faithfulness of $\Psi$
		implies $\pi\circ s=\Id_M$.
		Therefore, the sequence of $U(\g)$-bimodules $F_d\o\A_\la\xrightarrow{\pi} M\to 0$ splits, and so
		$F_d\o\A_\la$ is semisimple as a $U(\g)$-bimodule.
	\end{proof}

	\begin{proposition}\label{prop:projectivityofPhiL}
		The $U(\g)$-bimodule $\Phi^\L(\A_\la)_{d}$ is a direct summand of
		$F_d\o\A_\la$ in $\HC_J$. In particular, it is a finitely generated projective right
		$\A_\la$-module.
	\end{proposition}
	\begin{proof}
		Recall the canonical epimorphism of $U(\g)$-bimodules \eqref{eq:piL}
		\[
		\pi_d^\L:F_d\o\A_\la\twoheadrightarrow\Phi^\L(\A_\la)_d,\quad \al\o [a]\mapsto [\al]\o [a].
		\]
		By Lemma~\ref{lm:Psi-reduction},
		$F_d\o\A_\la$ is semisimple, so $\pi_d^\L$ admits a
		$U(\g)$-bimodule section. Since both modules belong to
		$\HC_J$ by Lemma~\ref{lm:HCbimod} and Lemma~\ref{su:lm:HC}, we have
		$F_d\o\A_\la\cong \Phi^\L(\A_\la)_d\op \ker(\pi^\L_d)$ in $\HC_J$.
		In particular, this splitting is right $\A_\la$-linear.
		Since $F_d$ is finite-dimensional, we have
		$F_d\o\A_\la\cong\A_\la^{\dim F_d}$ as right $\A_\la$-modules.
		Thus $\Phi^\L(\A_\la)_d$ is a finitely generated projective
		right $\A_\la$-module.
	\end{proof}
	
	\begin{coro}\label{lm:PhiLR-projective}
		For every $d\geq0$, $\Phi^\L(\A)_d$ is a finitely generated projective
		right $\A$-module.
	\end{coro}
	\begin{proof}
		Since $	\A\cong\prod_{[\la]\in[\Pr^k]}\A_\la$ has finitely many components, we have
		\[
		\Phi^\L(\A)_d\cong \bigoplus_{[\la]\in[\Pr^k]}\Phi^\L(\A_\la)_d.
		\]
		By 	Proposition~\ref{prop:projectivityofPhiL},	each summand is a finitely generated projective right $\A_\la$-module. Hence $\Phi^\L(\A)_d$ is a finitely generated
		projective right $\A$-module.
	\end{proof}

	\subsection{Strong identity condition for the admissible level affine VOA $L_k(\g)$}\label{su:subsec:theorem}
	Let $k$ be admissible. By Theorem~\ref{thm:crit} $(c)$ and Corollary~\ref{lm:PhiLR-projective}, it suffices to show that the canonical map
	$$\Theta'_d:\Phi^\sR(\A)_{-d}\ra\Hom_{\A^{\mathrm{op}}}(\Phi^\L(\A)_{d},\A),\qquad  \Theta'_d(x)(y)=x\star y\in \A,$$
	is bijective for every $d\geq0$.

	Let $[\la]\in[\Pr^k]$ and $J=J_\la$. We use the graded dual notation of \eqref{eq:graded-Zhu-dual} over $\A_\la$. The contraction pairing
	$\star:\Phi^\sR(\A)_{-d}\otimes\Phi^\L(\A)_d\to\A$
	\eqref{eq:RealStar} is $\A$-$\A$-bilinear. Hence the pairings
	between  distinct $[\la]$-components vanish, and $\star$ restricts
	to contractions
	\[
	\star:\Phi^\sR(\A_\la)_{-d}\otimes\Phi^\L(\A_\la)_d
	\to\A_\la.\]
	Therefore, the canonical map
	$\Theta_d:\Phi^\L(\A)_d\to\Phi^\sR(\A)^{\vee_\A}_d$
	\eqref{eq:thetad} decomposes as the direct product, over
	$[\la]\in[\Pr^k]$, of the maps
	\begin{equation}\label{eq:Thetalambdad}
		\Theta_{d,\la}:\Phi^\L(\A_\la)_d
		\ra\Phi^\sR(\A_\la)^{\vee_{\A_\la}}_d,
		\qquad y\mapsto(x\mapsto x\star y),
	\end{equation}
	where
	$	\Phi^\sR(\A_\la)^{\vee_{\A_\la}}_d
	=\Hom_{\A_\la}\bigl(\Phi^\sR(\A_\la)_{-d},\A_\la\bigr)$, the space of left $\A_\la$-module homomorphisms.
	\begin{lemma}\label{lm:HomHC}
		The graded component $\Phi^\sR(\A_\la)^{\vee_{\A_\la}}_d$ is a $U(\g)$-bimodule under the actions
		\begin{equation}\label{eq:Ugbimoduleaction}
			(a.\varphi)(x)=\varphi(xa(0)),\quad
			(\varphi.a)(x)=\varphi(x)[a],\quad a\in\g,\ x\in \Phi^\sR(\A_\la)_{-d}.
		\end{equation}
		Furthermore, it is in $\HC_J$, and $\Theta_{d,\la}$ in \eqref{eq:Thetalambdad} is a morphism in the category $\HC_J$. 
	\end{lemma}
	\begin{proof}
		It is easy to verify that the two actions in \eqref{eq:Ugbimoduleaction} commute, we omit the details. Applying $\Hom_{\A_\la}(-,\A_\la)$ to the epimorphism \eqref{eq:piR}, we obtain the embedding
		\[
		\iota_{d,\la}:\Phi^\sR(\A_\la)^{\vee_{\A_\la}}_d
		\hookrightarrow\Hom_\C(F'_d,\A_\la)\cong(F'_d)^*\o\A_\la,\qquad
		\varphi\mapsto\bigl(u\mapsto\varphi([1]\o[u])\bigr).
		\]
Similar to the proof of Lemma~\ref{lm:conindO}, it follows from \eqref{eq:rightadjonFdtensorAlambda} and the left $\A_\la$-linearity of $\varphi$ that
		\[
		\iota_{d,\la}(a.\varphi)(u)
		=[a]\iota_{d,\la}(\varphi)(u)-\iota_{d,\la}(\varphi)((\ad(a))(u))
		=(a.\iota_{d,\la}(\varphi))(u).
		\]
	On the other hand, the right $\A_\la$-linearity follows from right multiplication. Thus $\iota_{d,\la}$ is a $U(\g)$-bimodule embedding.
		
		By the proof of Lemma~\ref{lm:HCbimod}, $(F'_d)^*\o\A_\la$ belongs to $\HC_J$. The image of $\iota_{d,\la}$ inherits the locally finite adjoint action and is annihilated by $J$ on the right. It is also finitely generated on the right, since $\A_\la$, as a quotient of $U(\g)$, is right Noetherian and $(F'_d)^*\o\A_\la$ is finite free over $\A_\la$ on the right. Hence $\Phi^\sR(\A_\la)^{\vee_{\A_\la}}_d$ belongs to $\HC_J$.
		
		Finally, $\Theta_{d,\la}$ is right $\A_\la$-linear by \eqref{eq:Thetalambdad}. By Lemma~\ref{lm:star}, we have
		\[
		\Theta_{d,\la}(a(0)y)(x)=x\star(a(0)y)=(xa(0))\star y=(a.\Theta_{d,\la}(y))(x).
		\]
		Since $\Phi^\L(\A_\la)_d$ belongs to $\HC_J$ by Lemma~\ref{su:lm:HC}, $\Theta_{d,\la}$ is a morphism in $\HC_J$.
	\end{proof}

	Recall the anti-involutions $\theta$ and $\bar\theta$ in
	\eqref{eq:involution} and \eqref{eq:involutionA} of $\scrU$ and $\A$, respectively. Since $\theta$ reverses
	degrees and exchanges $\rN^1_\L\scrU$ with $\rN^1_\sR\scrU$, it induces
	a linear isomorphism
	\[
	\theta:\Phi^\sR(\A)_{-d}\ra\Phi^\L(\A)_d,\qquad
	[a]\o[u]\mapsto[\theta(u)]\o\bar\theta([a]),
	\]
	where $[a]\in\A$ and $u\in\scrU_{-d}$. For $x\in \Phi^\sR(\A)_{-d}$ and $[a]\in \A$, since 
	$\theta([a].x)=\theta(x).\bar\theta([a])$ and $\Phi^\L(\A)_d$ is a
	finitely generated projective right $\A$-module by 
	Lemma~\ref{lm:PhiLR-projective}, it follows that $\Phi^\sR(\A)_{-d}$ is
	finitely generated projective left $\A$-module. Hence
	$\Phi^\sR(\A_\la)_{-d}$ is a 	finitely generated projective left  $\A_\la$-module.
	\begin{lemma}
		For any $[\la]\in [\Pr^k]$ and $d\geq 0$, we have an isomorphism of left $U(\g)$-modules 
		\begin{equation}\label{eq:Homisousingprojectivity}
			\begin{aligned}
				\eta:	\Phi^\sR(\A_\la)^{\vee_{\A_\la}}_d\o_{\A_\la}L(\la)&\cong\Hom_{\A_\la}(\Phi^\sR(\A_\la)_{-d},L(\la)),\\
				\varphi\o v&\mapsto(x\mapsto\varphi(x).v),
			\end{aligned}
		\end{equation}
		where the left $U(\g)$-action on $\Hom_{\A_\la}(\Phi^\sR(\A_\la)_{-d},L(\la))$ is given by \eqref{eq:Ugbimoduleaction}. 
	\end{lemma}	
	\begin{proof}
		Since $P=\Phi^\sR(\A_\la)_{-d}$ is a finitely generated projective left $\A_\la$-module, there exist elements $\{p_1,\ds,p_n\}\subset P$ and $\{\epsilon_1,\ds,\epsilon_n\}\subset \Phi^\sR(\A_\la)^{\vee_{\A_\la}}_d$ such that 
		$
		x=\sum_{i=1}^n\epsilon_i(x).p_i,
		$ for all $x\in P$. 
		We may define $\tau: \Hom_{\A_\la}(P,L(\la))\to \Phi^\sR(\A_\la)^{\vee_{\A_\la}}_d\o_{\A_\la}L(\la),\ f\mapsto \tau(f)$, where 
		\[
		\tau(f)=\sum_{i=1}^n \epsilon_i\o f(p_i),\quad f(p_i)\in L(\la).
		\]
		It is easy to check that $\tau$ is an inverse of $\eta$ \eqref{eq:Homisousingprojectivity}. Moreover, for any $a\in \g$, we have 
		\begin{align*}
			\eta\bigl(a.(\varphi\otimes v)\bigr)(x)
			&=\eta\bigl((a.\varphi)\otimes v\bigr)(x)=\varphi(xa(0)). v=\eta(\varphi\otimes v)(xa(0))\\
			&=\bigl(a.\eta(\varphi\otimes v)\bigr)(x),
		\end{align*}
		where the last equality follows from \eqref{eq:Ugbimoduleaction}. Hence $\eta$ is an isomorphism. 
	\end{proof}
	\begin{proposition}\label{lm:affine-theta-isomorphism}
		Let $d\geq0$. The map $\Theta_d:\Phi^\L(\A)_d\to\Phi^\sR(\A)^{\vee_\A}_d$ in \eqref{eq:thetad} is an isomorphism.
	\end{proposition}
	\begin{proof}
		It suffices to show that for each block $[\la]\in [\Pr^k]$, the map $\Theta_{d,\la}$ \eqref{eq:Thetalambdad} is an isomorphism. By Lemma~\ref{lm:BG}, $\Psi:\HC_\la\to\O$ is fully faithful. For $X\in\HC_J$, Lemma~\ref{lm:Psi-reduction} gives $\Psi(X)\cong X\o_{\A_\la}L(\la)$. 
		It follows from \eqref{eq:PhiL} that
		\[
		\Psi(\Phi^\L(\A_\la)_d)
		\cong\Phi^\L(\A_\la)_d\o_{\A_\la}L(\la)
		\cong (\scrU/\mathsf N^1_\L\scrU)_d\o_{\scrU_0}L(\la) =\Phi^\L(L(\la))_d.
		\]
		Since the $U(\g)$-bimodule $\Phi^\sR(\A_\la)^{\vee_{\A_\la}}_d$ is in $\HC_J$ by Lemma~\ref{lm:HomHC}, we may apply $\Psi$ to it and using the isomorphism \eqref{eq:Homisousingprojectivity}, we have 
		\begin{align*}
			\Psi\!\left(\Phi^\sR(\A_\la)^{\vee_{\A_\la}}_d\right)
			&\cong\Phi^\sR(\A_\la)^{\vee_{\A_\la}}_d\o_{\A_\la}L(\la)\\
			&\cong\Hom_{\A_\la}(\Phi^\sR(\A_\la)_{-d},L(\la))
			\cong\Coind(L(\la))_d,
		\end{align*}
		where the first isomorphism follows from Lemma~\ref{lm:Psi-reduction},
		and the last follows from \eqref{eq:blockdec} and \eqref{eq:coind-action}. We have the following diagram
		\[
		\begin{tikzcd}
			\Phi^\L(\A_\la)_{d}\arrow[r,"\Theta_{d,\la}"] \arrow[d,dashed,mapsto,"\Psi"]& \Phi^\sR(\A_\la)^{\vee_{\A_\la}}_d\arrow[d,dashed,mapsto,"\Psi"] & \HC_J\arrow[d,"\Psi"]\\
			\Phi^\L(\A_\la)_d\o_{\A_\la}L(\la)\arrow[r,"\Psi(\Theta_{d,\la})"] \arrow[d,"\simeq"']& \Phi^\sR(\A_\la)^{\vee_{\A_\la}}_d\o_{\A_\la}L(\la)\arrow[d,"\eta","\simeq"']& \O\\
			\Phi^\L(L(\la))_{d}\arrow[r,"\can_{L(\la)}(d)"] &\Coind(L(\la))_d &
		\end{tikzcd}		
		\]
		By the definition of the functor $\Psi$, we have $\Psi(\Theta_{d,\la})(y\o v)=\Theta_{d,\la}(y)\o v$, for $y\in \Phi^\L(\A_\la)_{d}$ and $v\in L(\la)$. Then by \eqref{eq:Homisousingprojectivity}, we have 
		\[
		\eta\bigl(\Psi(\Theta_{d,\lambda})(y\otimes v)\bigr)(x)
		=\eta\bigl(\Theta_{d,\lambda}(y)\otimes v\bigr)(x)=\Theta_{d,\lambda}(y)(x). v=(x\star y). v.
		\]
		Therefore, the isomorphism on the bottom layer is given by $y\o v\mapsto x\mapsto(x\star y).v$, which is exactly $\can_{L(\la)}(d)$ in
		\eqref{eq:canLnu}. 
		By Proposition~\ref{su:lm:Psi}, $\can_{L(\la)}(d)$ is an isomorphism. 
		Since $\Psi$ is fully faithful by Lemma~\ref{lm:BG},
		$\Theta_{d,\la}$ is also an isomorphism. 
	\end{proof}

	\begin{theorem}\label{thm:strongunit}\label{su:prop:theta}\label{su:rm:antiinv}
		Let $k$ be an admissible level. Then $L_k(\g)$ satisfies the strong identity condition.	For every $d\geq0$, $\Phi^\L(\A)_d$ is a finitely generated projective right $\A$-module, and
		\[
		\fA_d\cong\End_{\A^{\mathrm{op}}}\bigl(\Phi^\L(\A)_d\bigr).
		\]
	\end{theorem}
	\begin{proof}
		The anti-involution $\theta:\Phi^\sR(\A)_{-d}\ra\Phi^\L(\A)_d$
		induces a linear isomorphism
		\[
		\theta^\ast:		\Phi^\sR(\A)^{\vee_\A}_d
		\ra\Hom_{\A^{\mathrm{op}}}(\Phi^\L(\A)_d,\A),\qquad
		\varphi\mapsto\bigl(y\mapsto\bar\theta(\varphi(\theta(y)))\bigr).
		\]
		The image is a right $\A$-module homomorphism since $\theta(y[a])=\bar\theta([a])\theta(y)$.
		Since $\theta$ reverses multiplication in $\scrU$, for
		$x\in\Phi^\sR(\A)_{-d}$ and $y\in\Phi^\L(\A)_d$, we have
		\[ \bar\theta\bigl(\Theta_d(\theta(x))(\theta(y))\bigr)
		=\bar\theta\bigl(\theta(y)\star\theta(x)\bigr)
		=x\star y=\Theta'_d(x)(y).	\]
		In other words, the following diagram commutes
		\[
		\begin{tikzcd}
			\Phi^\L(\A)_d\arrow[r,"\Theta_d"]\arrow[d,"\theta","\simeq"']& \Phi^\sR(\A)^{\vee_\A}_d\arrow[d,"\theta^\ast","\simeq"']\\
			\Phi^\sR(\A)_{-d}\arrow[r,"\Theta'_d"]& \Hom_{\A^{\mathrm{op}}}(\Phi^\L(\A)_{d},\A). 
		\end{tikzcd}
		\]
		By Proposition~\ref{lm:affine-theta-isomorphism}, $\Theta_d$ is bijective.	Thus $\Theta'_d:\Phi^\sR(\A)_{-d}\ra\Hom_{\A^{\mathrm{op}}}(\Phi^\L(\A)_{d},\A)$ in \eqref{eq:thetad'} is  bijective. 
		Then by Lemma~\ref{lm:PhiLR-projective}, condition $(c)$ of
		Theorem~\ref{thm:crit} holds for every $d\geq0$. The conclusion follows.
	\end{proof}
	Recall that the adjoint equivalence \eqref{eq:AL26-equivalence} fits into the following diagram, see \cite[Definition~3.1 and Theorem~3.2]{AL26}.
	\begin{equation}\label{eq:cats}
		\begin{tikzcd}[row sep=large, column sep=large]
			\O_{k,\Ord}\arrow[r,hook]\arrow[d,dashed,"\Om",shift left=2.5pt]
			&\O_{k}(L_k(\g))\arrow[r,hook]\arrow[d,dashed,"\Om",shift left=2.5pt]
			&\Adm(L_k(\g))\arrow[d,"\Om",shift left=2.5pt]\\
			\O^{\fin}_{k,\Ord}\arrow[r,hook]\arrow[u,dashed,"\Phi^\L",shift left=2.5pt]
			&\O^{\fin}_{k}\arrow[r,hook]\arrow[u,dashed,"\Phi^\L",shift left=2.5pt]
			&\Mod(\A),\arrow[u,"\Phi^\L",shift left=2.5pt]
		\end{tikzcd}
	\end{equation}
	where $\O_{k,\Ord}$ is the full subcategory of ordinary modules in $\O_k(L_k(\g))$, and $\O^{\fin}_{k,\Ord}$ is its essential image under $\Om$. We take all $L_k(\g)$-module homomorphisms as morphisms in $\Adm(L_k(\g))$.
	
	With the strong identities condition for $L_k(\g)$ in Theorem~\ref{thm:strongunit}, by \cite[Theorem~13.15]{GL26}, the equivalence in the middle column extends to the categories in the right-hand column.
	
	\begin{coro}\label{cor:affine-zhu-equivalence}
		Let $k$ be an admissible level and let $\A=A(L_k(\g))$. Then the adjoint functors
		\[
		\Phi^\L:\Mod(\A)\rightleftarrows\Adm(L_k(\g)):\Om
		\]
		give an equivalence of categories.
		In particular, for any $\nu\in\Pr^k$, we have
		\begin{equation}\label{eq:irreduciblegeneralzdVerma}
			\hat L_k(\nu)\cong\Phi^\L(\Om(\hat L_k(\nu)))\cong \Phi^\L(L(\nu)).
		\end{equation}
		In other words, any irreducible $L_k(\g)$-module is a generalized Verma module induced from its bottom degree $L(\nu)$.
	\end{coro}
	Note that \eqref{eq:irreduciblegeneralzdVerma} holds for {\bf all} principal admissible
	weights $\la\in\Pr^k$, including those with $\la\notin\Pr^k_\Z$. For these 
	non-integral weights, the bottom degree $L(\la)$ is infinite-dimensional.
	

	\section{Coinvariants in genus one form a vector bundle}\label{sec:bundle}
	
	Let $V=L_k(\g)$ be the affine VOA at an admissible level $k$, and let
	$W^1,\ds,W^n\in\O_{k,\Ord}$ be ordinary modules attached at the marked points.
	In this section, we show that the sheaf of coinvariants
	$\VV_{1,n}(L_k(\g);W^\bullet)$ is a vector bundle on $\Mbar_{1,n}$
	(Corollary~\ref{thm:bundle}). 
	Once coherence is established, local freeness
	follows from the strong identity condition (Theorem~\ref{thm:strongunit}).
	To prove coherence, we use propagation of vacua together with the 
	fact that the associated variety $X_V$ of $V=L_k(\g)$ is contained in the nilpotent cone $\mathcal N$ of $\g$.
	
	\subsection{Sheaves of coinvariants}\label{subsec:coinvariants}
	We first recall the sheaves of coinvariants in \cite{DGT21,DGT24}. Let $(\pi\colon\CC\to T,P_\bullet,t_\bullet)$
	be a family of stable pointed curves over a smooth scheme $T$, with formal coordinates $t_i$ at the
	sections $P_i$, and let $M^1,\dots,M^n$ be $V$-modules, $M^\bullet=M^1\o\cdots\o M^n$. Working locally on $T$, let
	\[
	\LL_{\CC\setminus P_\bullet}(V)=H^0(\CC\setminus P_\bullet,(\mathscr V_\CC\o\omega_{\CC/T})/\mathrm{Im}\nabla)
	\]
	be the {\em chiral Lie algebra}. 
	Given a section $\sigma$ of $	\LL_{\CC\setminus P_\bullet}(V)$, denote by $\sigma_{P_i}$ its restriction to the punctured
	formal disc at $P_i$, expressed in the coordinate $t_i$. Then the action of $\si$ on $M^\bullet\o\O_T$ is $\O_T$-linear and is given by
	\begin{equation}\label{eq:chiral-action}
		\sigma.(u^1\o\cdots\o u^n)
		=\sum_{i=1}^n u^1\o\cdots\o(\sigma_{P_i}.u^i)\o\cdots\o u^n,
		\qquad u^i\in M^i,
	\end{equation}
	where a local class $[a\o t_i^m]\in L(V)_{t_i}$ acts on $M^i$
	by $a_{(m)}$ for $a\in V$ and $m\in\Z$.
	
	If $\CC\setminus P_\bullet(T)$ is affine over $T$, the sheaf of coinvariants is the quotient of
	$M^\bullet\o\O_T$ by the $\O_T$-submodule generated locally by the vectors in \eqref{eq:chiral-action}
	\cite[\S4.1]{DGT24}. Otherwise $V$ is inserted at
	further sections, which does not change the coinvariants \cite[Theorem~4.3.1]{DGT24}. The formation of
	coinvariants commutes with base change \cite[Lemma~4.1.1]{DGK25}. For modules with rational
	conformal weights, the sheaves descend to $\Mbar_{g,n}$ \cite[\S8.7]{DGT24}.
	
	In this section, we take ordinary $V$-modules in the full subcategory
	$\Ocat_{k,\Ord}\ssq\Ocat_k(L_k(\g))$ shown in the top row of \eqref{eq:cats} (see \cite[Definition~3.1(3)]{AL26}). By Lemma~\ref{lm:arakawa}, such a
	module is a finite direct sum of modules
	$\hat L_k(\la)$ with $\la\in\Pr^k_\Z$. The conformal weight
	$h_\la=(\la|\la+2\rho)/2(k+h^\vee)$ of $\hat L_k(\la)$ is rational. 
	For ordinary modules
	$W^1,\dots,W^n$, we write 
	$$\VV_{1,n}(L_k(\g);W^\bullet)$$ for the descended sheaf on $\Mbar_{1,n}$ \cite{DGT21},
	$\VV_{1,n}(L_k(\g);W^\bullet)_b$ for its stalk and $\VV_{1,n}(L_k(\g);W^\bullet)(b)$ for its fibre at $b$.  At a closed point
	$b=(C,P_\bullet)$ of  $\Mbar_{1,n}$ the fibre is the space of coinvariants $[W^\bullet]_{(C,P_\bullet)}$. The space of  \emph{conformal blocks}
	at $b$ is the linear dual space $\mathscr C(W^\bullet)_{(C,P_\bullet)}=[W^\bullet]^\ast_{(C,P_\bullet)}$.
	
	Note that coherence and local freeness can be checked étale locally. Both properties are preserved under tensoring with a line bundle. 
	Let $T\to\Mbar_{1,n}$ be an étale chart, where $T$ is a smooth connected affine scheme. 
	After refining the chart if necessary, we choose a formal coordinate along each
	marked section of the pulled-back family. Denote the sheaf of coinvariants of this family by $\VV_T$.
	
	Since the category $\Ocat_{k,\Ord}$ is semisimple \cite{A16}, we may assume that $W^i=\hat L_k(\la_i)$ with $\la_i\in\Pr^k_\Z$ in $\VV_{1,n}(L_k(\g);W^\bullet)$. By Proposition~\ref{su:lm:Psi}, $W^i$ is generated by its
	bottom degree $W^i(0)=L(\la_i)$. Hence, with $F_d$ as in \eqref{eq:F_d}, we have
	\begin{equation}\label{eq:bundle-words}
		W^i(d)=\spn\{a^1(-n_1)\ds a^r(-n_r)u:
		a^j\in\g,\ n_j\geq1,\ n_1+\ds+n_r=d,\ u\in W^i(0)\},
	\end{equation}
	and similarly for $V$, with $V(0)=\C\vac$.
	
	\subsection{Coinvariants in genus one are coherent}\label{subsec:bundle-coherent}
	
	Recall that the $C_2$-algebra of $V$ is $R_V=V/C_2(V)$, where
	$C_2(V)=\spn\{u_{(-2)}v:u,v\in V\}$ \cite{Z}. Write $\bar u$ for $u+C_2(V)\in R_V$.
	The product and Poisson bracket on $R_V$ are given by
	$\bar u\cdot\bar v=\overline{u_{(-1)}v}$ and $\{\bar u,\bar v\}=\overline{u_{(0)}v}$, respectively.
	
	Recall that a finitely strongly generated vertex algebra $V$ is called {\bf quasi-lisse} if its
	associated variety $X_V=\Specm R_V$ has finitely many symplectic leaves \cite[Definition~2.1]{AK18}.
	
	For $V=L_k(\g)$, the zero modes
	give a $\g$-action on $R_V$ by $a.\bar v=\overline{a(0)v}$. The quotient map
	$V^k(\g)\twoheadrightarrow V$ induces a $\g$-equivariant epimorphism of graded commutative algebras
	\begin{equation}\label{eq:affine-C2-quotient}
		\Sym(\g)\cong R_{V^k(\g)}\twoheadrightarrow R_V,\qquad
		a\mapsto\overline{a(-1)\vac},\quad a\in\g,
	\end{equation}
	where $\g$ acts on $\Sym(\g)$ by the adjoint action \cite[\S2.5]{A15}.
	
	\begin{lemma}[{\cite[Lemma~6.1]{AK18}}]\label{lm:admissible-quasi-lisse}
		For every admissible level $k$, the affine vertex algebra $V=L_k(\g)$ is quasi-lisse.
		By \eqref{eq:affine-C2-quotient}, $R_V$ is finitely generated as an associative algebra. 
	\end{lemma}
	
	For a $\g$-module $M$, denote by $M_\g=M/\g M$ the space of coinvariants, where $\g M=\spn\{a.m:a\in\g,\ m\in M\}$, and by $M^\g=\{m\in M:a.m=0 \text{ for all } a\in\g\}$ the space of invariants. For a $\g$-module $E$, we define $(R_V\o E)_\g$ and $(R_V\o E)^\g$
	with respect to the diagonal action
	\[
	a.(\bar v\o e)=\overline{a(0)v}\o e+\bar v\o(a.e),\qquad a\in\g,\ v\in V,\ e\in E.
	\]
	
	\begin{proposition} \label{prop:finite}
		Let $E$ be a finite-dimensional $\g$-module. Then  $(R_V\otimes E)_\g$ is finite-dimensional.
	\end{proposition}
	\begin{proof}
		By \eqref{eq:affine-C2-quotient}, each $E\otimes R_V(d)$ is a finite-dimensional $\g$-module.
		By complete reducibility in each degree and taking the direct sum over $d\geq0$, we obtain
		\[
		(E\otimes R_V)_\g\cong(E\otimes R_V)^\g.
		\]
		Let $J=\Sym(\g)^\g$ and let $J_+$ be its augmentation ideal. The algebra $J$ is generated by
		$\rk\,\g$ homogeneous elements of positive degree \cite[p.~520]{Kos63}, whose common zero set is
		the nilpotent cone $\mathcal N$ under the identification $\g^*\cong\g$ given by the invariant form
		\cite[Theorem~9.1]{Kos59}. Since $k$ is admissible, $X_V\subseteq\mathcal N$ by
		\cite[Theorem~5.3.1]{A15}. Hence the image of each of these generators in $R_V$ is nilpotent
		by the Nullstellensatz. Thus $J_+^{n_0}$ acts by zero
		on $R_V$ for some $n_0\geq1$. Since $J/J_+^{n_0}$ is finite-dimensional, it suffices to show
		that $(E\otimes R_V)^\g$ is finitely generated over $J$. By complete reducibility in each
		degree, \eqref{eq:affine-C2-quotient} gives a surjection
		$(E\otimes\Sym(\g))^\g\twoheadrightarrow(E\otimes R_V)^\g$ of $J$-modules.
		
		We claim that $(E \otimes \Sym (\g))^\g$ is finitely generated as a $J$-module. Put $A = E \otimes \Sym (\g)$, it is a finitely generated $\Sym(\g)$ module, its submodule $\Sym (\g) \cdot A^\g$ is finitely generated because $\Sym (\g)$ is Noetherian. Let $m_1, \dots m_r \in A^\g$ be the generators. Since $\Sym^d (\g)$ and $E \otimes \Sym^d (\g)$ are finite-dimensional, complete reducibility yields two projections: $\rho: \Sym(\g) \rightarrow J = \Sym (\g)^\g$ and $\rho_A: A \rightarrow A^\g$, compatible by $\rho_A(um_i) = \rho(u)m_i$. Hence for any $m \in A^\g \subseteq \Sym(\g) \cdot A^{\g}$ we can write
		\[
		m = \rho_A(m) = \sum_i \rho_A\left( u_i m_i \right) = \sum_i \rho(u_i) m_i, \qquad u_i \in \Sym(\g)
		\]
		thus $m_1,\dots, m_r$ generate $(E \otimes \Sym (\g))^\g$ over $J$.
	\end{proof}

	Let $C$ be a connected nodal curve of arithmetic genus one, $\Gamma$ its dual graph and $\{C_v\}_{v}$ its irreducible components, with normalizations $\tilde{C}_v \rightarrow C_v$. The genus formula $1 = \sum_v g(\tilde{C}_v) + b_1(\Gamma)$ implies that either there is a unique $v$ with $g(\tilde{C}_v)=1$ and $\Gamma$ is a tree, or $\tilde{C}_v\cong \mathbb P^1$ for all $v$ and $\Gamma$ has one cycle. We call the minimal subcurve of arithmetic genus one the \emph{core} of $C$. The other components of the curve form the rational tails.

	\begin{proposition}\label{eq:no-simple-pole} 
		Let $C$ be a connected nodal curve of arithmetic genus one, and $Q$ a smooth point of $C$ on its
		core. Then $H^0(C,\O_C(Q))=\C$: a regular function on $C\setminus\{Q\}$ with at most a simple pole at $Q$ is constant.
	\end{proposition}
	\begin{proof}
		Let $f$ be a function with a simple pole at $Q$, let $Z$ be the core and $\nu:\tilde{Z} \rightarrow Z$ its normalization. We arrive at contradiction by constructing a meromorphic differential $\eta$ on $\tilde{Z}$ regular and nonzero at $Q$ and applying the residue theorem to show that $\Res_Q \eta \nu^* f=0$. That is, $f$ is regular at $Q$. A regular function on proper connected reduced $C$ is then constant. 
		
		If $Z$ is a genus 1 curve, it is smooth since the dual graph is a tree. Pick nonzero $\eta \in H^1(Z,\omega)$, it is a nonvanishing differential. The only pole of $f \eta$ is at $Q$, so $\Res_Q (f \eta)=0$.
		
		If $Z = \bigcup_{i=1}^r Z_i$ is a cycle of rational curves ($r\ge1$), $\tilde{Z}_i\cong \mathbb P^1$. Let $y_i,y_i' \in \tilde{Z}_i$ be two points over the cycle nodes, so $\nu(y_i) = \nu(y_{i+1}')$ with indices $\mod r$. Choose the coordinates so that the differential $\eta_i = \frac{dt}{t}$ has poles at $y_i$,$y_i'$. The residue theorem on $\tilde{Z}_i$ gives 
		\[
		f(\nu(y_i)) - f(\nu(y_i')) + \delta_{ij} \Res_Q (f \eta_j) =0, \qquad Q \in Z_j.
		\]
		Since $\nu(y_i') = \nu(y_{i+1})$, the sum over components yields $\Res_Q (f \eta_j) =0$
	\end{proof}
	
	Let $\pi\colon \CC \rightarrow S$ be a flat proper family of connected nodal curves of arithmetic genus one over an integral Noetherian affine scheme $S$. Let $D$ be a finite set of pairwise disjoint sections of $\pi$ in its smooth locus, with formal coordinates $t_x$, $x \in D$, such that $U = \CC \setminus D(S)$ is affine. Put
	\[
	\hat{\mathscr K}_D = \bigoplus_{x \in D} \O(S)(\!(t_x)\!), \qquad \hat{\O}_D = \bigoplus_{x\in D} \O(S)\lb t_x \rb
	\]
	and identify a function on $U$ with its expansions in $\hat{\mathscr K}_D$. For $x \in D$ and $m \in \Z$ write $t_x^m$ for the element of $\hat{\mathscr K}_D$ with component $t_x^m$ at $x$ and $0$ at the other points. The following proposition writes $\hat{\mathscr K}_D$ as a sum of its $\O(S)$-submodules corresponding to global, meromorphic and regular parts.
	
	\begin{proposition}\label{prop:sections_split}
		Let $Q\in D$, and let $s\in S$ be a closed point such that $Q(s)$ lies on the core of its fibre.
		Then, over a principal open neighbourhood of $s$ the following holds.
		\begin{equation}\label{eq:sections_split}
			\hat{\mathscr K}_D=H^0(U,\O_U)+\O(S)\,t_Q^{-1}+\hat{\O}_D .
		\end{equation}
	\end{proposition}
	\begin{proof}
		Let $C_s$ be the fibre over $s$, consider the short exact sequence $0 \rightarrow \O_\CC \rightarrow \O_\CC(*D) \rightarrow \O_\CC(*D)/\O_\CC \rightarrow 0$. We claim that the exact sequence of its cohomology is 
		\[
		\rightarrow H^0(U,\O_U) \xrightarrow{\pp} \bigoplus_{x \in D} t_x^{-1} \O(S)[t_x^{-1}] \xrightarrow{\delta} H^0(S, R^1 \pi_* \O_\CC) \rightarrow,
		\]
		where the first map is the principal part map.
		The first term is $H^0(\CC, \O_\CC(*D)) = H^0(\CC,j_*\O_U) = H^0(U,\O_U)$ for $j:U \rightarrow \CC$. The second term is global sections of $\bigcup_m \O(mD)/\O$, at each puncture $\O(mx)/\O$ locally  $t^{-1} \O(S)\otimes \C[t^{-1}]/(t^{-m})$. The result follows from the fact that $H^0$ commutes with filtered colimits \cite[Proposition~III.2.9]{Hartshorne}. Finally, by \cite[Proposition~III.8.5]{Hartshorne}, $H^1(\CC, \O_\CC) = H^0(S,R^1\pi_* \O_\CC)$, hence the third term. 
		
		The base $S$ is integral and $h^1(C_y,\O_{C_y})=p_a(C_y)=1$ for all $y\in S$, so Grauert theorem  \cite[Corollary III.12.9]{Hartshorne} applies: $R^1\pi_*\O_\CC$ is a line bundle and $R^1\pi_* \O_\CC \otimes \kappa(s) \cong H^1(C_s,\O_{C_s})$. Since all three sheaves in the short exact sequence are flat, the restricted sequence for $D(s) \subset C_s$ is exact and coboundary maps commute with the restriction to $s$.  
		Thus the value $\delta(t_Q^{-1})(s) \in H^1(C_s,\O_{C_s})$ is the coboundary of $t_Q^{-1}$ on $C_s$. It is non-zero, otherwise, by exactness, there is a regular function on $C_s \setminus D(s)$ with the only simple pole at $Q(s)$, contradicting Proposition \ref{eq:no-simple-pole}. Hence we can shrink $S$ to a principal open neighborhood of $s$ where $\delta(t_Q^{-1})$ is nonzero and $U$ remains affine. Then $\delta(t_Q^{-1})$ is a basis of the free rank-one $\O(S)$-module $H^0(S,R^1\pi_*\O_\CC)$. Hence for $x\in D$ and $m\ge 1$ we have $\delta(t_x^{-m}) = -c_{x,m} \delta(t_Q^{-1})$ for some $c_{x,m}\in \O(S)$. By exactness, there is $f \in H^0(U,\O_U)$ satisfying $pp(f) = t_x^{-m} + c_{x,m}t_Q^{-1}$.

		Let $R = H^0(U,\O_U) + \O(S) t_Q^{-1} + \hat{\O}_D$, it is an $\O(S)$-submodule of $\hat{\mathscr K}_D$.  It suffices to show that if $\phi \in \hat{\mathscr K}_D$, then it is also in $R$. Decompose $\phi  = \pp(\phi) + \phi_{\operatorname{reg}}$ into a principal part and a regular part. The regular part is an element of $\hat{\O}_D \subset R$. Since the principal part is a finite sum, it suffices to consider monomial $t_x^{-m}$. It can be written using above discussion as 
		\[
		t_x^{-m} = f - c_{x,m} t_Q^{-1} + \operatorname{reg} \in R , \qquad \operatorname{reg} \in \hat{\O}_D 
		\] 
		Therefore, $R = \hat{\mathscr K}_D$.
	\end{proof}
	
	A smooth affine connected scheme $S$ with etale map to $\Mbar_{1,n}$ is a \emph{chart} if the pullback to $S$ trivializes $(\operatorname{Aut} \O)^n$-torsor $\widetriangle{\Mbar}_{1,n}$, see \cite[\S2.2]{DGT21}. Any closed point of $\Mbar_{1,n}$  has an etale affine neighborhood, and one can further shrink the neighborhood to trivialize the torsor of formal coordinates. 
	
	\begin{thm}\label{thm:coherence}
		Let $n\ge 1$ and let $W^\bullet = W^1,\dots, W^n$ be ordinary $L_k(\g)$-modules at admissible level $k$. Then the sheaf of coinvariants $\VV_{1,n}(L_k(\g);W^\bullet)$ is coherent on $\Mbar_{1,n}$.  
	\end{thm}
	\begin{proof}
		Since coherence is etale-local, it suffices to prove coherence on charts covering $\Mbar_{1,n}$. Since $\VV_S$ is quasi-coherent \cite[\S5.2, Definition~1]{DGT21} and $S$ is Noetherian, it suffices to show that it is of finite type near $s$. Let $s\in S$ be a closed point and $C_s$ be the corresponding curve.   
		
		\noindent{\bf Step 1.} We choose the auxiliary sections.
		Let $\CC \rightarrow S$ be a family of curves as above and $(P_i)_{i=1}^n$ be sections. For closed $s\in S$ let $Q_s\in C_s$  be a smooth point on the core, away from other marked points. Introduce extra sections $(P_i)_{i=n+1}^{n'}$ so that $U:=\CC \setminus \{P_1(S), \dots P_{n'}(S)\}$ is affine \cite[\S5.2.2]{DGT21}. There is an etale shrinking of $S$ such that $D= \{P_1, \dots, P_{n'},Q\}$ are trivialized disjoint sections of the smooth locus. By Proposition \ref{prop:sections_split} we may shrink the neighborhood again so that \eqref{eq:sections_split} holds. 
		
		Now set $N = W \otimes V$, $W = \bigotimes_{i=1}^{n'} W^i $ with $W^i=V$ for $i>n$. Since $U$ is affine, the sheaf of coinvariants is \cite[\S5.2, Definition~1]{DGT21} (see also \cite[\S4.2]{DGT24} for smooth families) 
		\[
		\VV_S(S) = N \otimes \O(S) / \Rel, \qquad \Rel:= \LL_U(V)(S). (N \otimes \O(S))
		\]
		The action of the chiral Lie algebra $\LL_U(V)(S)$ is given through the restriction to its Laurent expansion at each point of $D$ via the canonical map \cite[(23)--(24)]{DGT24}
		\[
		\rho: \LL_U(V)(S) \rightarrow \LL_D(V)(S) = \bigoplus_{x \in D} (V \otimes \O(S)(\!(t_x)\!))/\Im \, \partial.
		\]

		\noindent{\bf Step 2.} We show that the global currents act trivially on coinvariants.  
		Define an $\O(S)$-linear map
		\[
		\g \otimes \hat{\mathscr K}_D \rightarrow \LL_D(V)(S), \qquad a \otimes \varphi  \mapsto \sum_{x\in D} \sum_{l \in \Z} \varphi_{x,l} a[l]_x
		\]
		where $a[l]_x \in \LL_x(V)(S)$ image of $a(l) \in \operatorname{End} L_k(\g)$. Elements $X \in \g \otimes \hat{\mathscr K}_D$ satisfy the affine Lie algebra commutation relations and act on $N \otimes \O(S)$ in a standard manner \cite{DGT24}. 
		\[
		[a\otimes\varphi,a'\otimes\varphi']=[a,a']\otimes\varphi\varphi'+k(a|a')\sum_x\operatorname{Res}_{t_x}\varphi'\,d\varphi
		\]
		As in the proof of \cite[Lemma 2.6.1]{DGT24}, $L_k(\g)(1) \otimes \O_\CC \cong \g \otimes \O_\CC \subset \mathscr V_\CC \otimes \omega_{\CC/S}$. For $a \otimes f \in \g \otimes H^0(U,\O_U)$ the section $\mathscr V_\CC \otimes \omega_{\CC/S}$ over $U$ is $a \otimes f_x(t_x)dt_x$, where $f_x \in \O(S)(\!(t_x)\!)$ is the expansion of $f$ at $x\in D$. Denote $\sigma(a\otimes f) \in \LL_U(V)(S)$, it defines an $\O(S)$-linear map 
		\[
		\sigma\colon \g \otimes H^0(U,\O_U) \rightarrow \LL_U(V)(S), \qquad \rho(\sigma(a \otimes f)) = a \otimes (f_x)_{x \in D} \in \g \otimes \hat{\mathscr K}_D ,
		\]
		Thus, $a\otimes f$ acts on $N \otimes \O(S)$ as $\sigma(a\otimes f) \in \LL_U(V)(S)$ and by definition of $\Rel$, $(a \otimes f)(N \otimes \O(S)) \subset \Rel$. In particular, notice that $f=1$ yields $a(N \otimes \O(S)) \subset \Rel$ (as it will be used in Step 5).
		
		\noindent{\bf Step 3.} We define the length filtration on coinvariants. Let $F_p \subset N \otimes \O(S)$ be the PBW filtration 
		\[
		F_p = \operatorname{span}_{\O(S)} \left( X_1 \dots X_j (w \otimes \mathbf{1}) \mid 0 \le j \le p,\ X_i \in \g \otimes \hat{\mathscr K}_D,\ w \in W(0)   \right)
		\]
		and $F_{-1}=0$. Then this filtration satisfies the following:
		\begin{enumerate}[label=(\alph*)]
			\item     It is exhaustive. Indeed, $L_k(\g)$ is strongly generated in degree one, hence any element of $W^i$ and hence $N$ is contained in some $F_p$.
			\item Since $[X_i,X_j]F_p \subset F_{p+1}$,  the action of $\g \otimes \hat{\mathscr K}_D$ is commutative on $\gr_\bullet F$.
			\item Regular operators $X \in \g \otimes \hat{\O}_D$ preserve the filtration: $X F_p \subset F_p$. Indeed, moving $X$ to the right using Lie bracket introduces terms from $F_p$ and at the terminal step $X (e \otimes 1)$ is zero if $\deg X >0$ and $X \in \operatorname{End}(N(0))$ if $\deg X =0$.
		\end{enumerate}
		
		We pass to the associated graded $\gr_\bullet N \otimes \O(S)$. It is a module over graded commutative algebra $\Sym_{\O(S)}(\g \otimes \hat{\mathscr K}_D)$, annihilated by regular elements and generated by $\gr_0 = N(0) \otimes \O(S)$. That is,
		\[
		\gr_\bullet N \otimes \O(S) = \Sym_{\O(S)} (\g \otimes (\hat{\mathscr K}_D / \hat{\O}_D )) \otimes_{\O(S)} (N(0) \otimes \O(S))
		\]
		
		The filtration on $N \otimes \O(S)$ induces a filtration on $\VV_S(S)$, and the associated graded $\gr_\bullet \VV_S(S)$ is the quotient of graded pieces. 
		
		\noindent{\bf Step 4.} We reduce to the modes at $Q$. We claim that $\gr_\bullet \VV_S(S)$ admits a surjection by the following span:
		\[
		\operatorname{span}_{\O(S)} \left( w \otimes a_1(-1)\dots a_p(-1) \mathbf{1} \mid a_i \in \g, w \in W(0)  \right) \stackrel{\gr}{\twoheadrightarrow} \gr_p \VV_S(S)
		\]
		By Proposition \ref{prop:sections_split}, the $\O(S)$-module $\g \otimes \hat{\mathscr K}_D/\hat{\O}_D$ is spanned by the images of global sections $a \otimes f \in \g \otimes H^0(U,\O_U)$ and by $a \otimes t_Q^{-1}$ for $a \in \g$. Recall that the filtration $F_\bullet$ on $N \otimes \O(S)$ is exhaustive, hence the associated graded of $\VV_S(S)$ is spanned by $X_1 \dots X_p (w \otimes \mathbf{1})$, where $X_i$ are either in $\g \otimes H^0(U,\O_U)$ or in $\hat{\O}_D$ or in $a \otimes t_Q^{-1} = a[-1]_Q$. However, by Step 2 the global functions are in $\Rel$, hence act trivially on the coinvariants. Moreover, on the associated graded $\hat{\O}_D$ acts by zero. Thus, we arrive at the claimed spanning set.
		
		\noindent{\bf Step 5.} We bound $\gr_p\VV_S(S)$ using the $C_2$-algebra $R_V$.
		Since $L_k(\g)$ is strongly generated in degree one, $V(p)$ is spanned by the words $a_1(-m_1)\dots a_r(-m_r)$, $a_i\in \g$, $m_i \ge 1$, $\sum_{i=1}^r m_i = p$. The last two conditions force $r \le p$ modes. The operator $a(-m)$ acts at $Q$ by $a \otimes t_Q^{-m}$, hence $W(0) \otimes V(p) \subset F_p$ and we define 
		\[
		\varphi_p: \O(S) \otimes W(0) \otimes V(p) \rightarrow \gr_p \VV_S(S), \qquad w \otimes v \mapsto [w \otimes v]
		\]
		where $[w \otimes v] \in F_p \VV_S(S)/F_{p-1}\VV_S(S)$. It is surjective by Step 4.
		
		We claim that $\varphi_p$ vanishes on $W(0) \otimes C_2(V)(p)$ and on $\g \cdot (W(0) \otimes V(p))$. For the second claim, $a(0)$ acts on $W(0) \otimes V(p)$ as $a \otimes 1$, hence the action image is in $\Rel$ by Step 2. For the first claim,  $C_2(V)=\sum_{m\ge2}\g(-m)V$ \cite[\S2.5]{A15}, so $C_2(V)(p)$ is spanned by $a(-m)v$ with $m \ge 2$, hence $a(-m)v$ has at most $p-1$ modes. This forces $W(0)\otimes C_2(V)(p) \subset F_{p-1} \subset \ker \varphi_p$. We conclude that $\varphi_p$ factors through a surjection 
		\[
		\O(S) \otimes (W(0) \otimes R_V(p))_\g \twoheadrightarrow \gr_p \VV_S(S).
		\]
		By Proposition \ref{prop:finite} for $E = W(0)$ we get that  $(W(0) \otimes R_V)_\g $ is finite-dimensional. Then $\gr_p = 0$ for $p \ge p_{\max}$, and $\VV_S(S) = \bigcup_{p < p_{\max}} F_p \VV_S(S)$ is a finite union of finitely generated free $\O(S)$-module quotients, hence a finitely generated $\O(S)$-module.
	\end{proof}
	
	\begin{corollary}\label{thm:bundle}
		Let $n\ge 1$ and let $W^\bullet = W^1,\dots, W^n$ be ordinary $L_k(\g)$-modules at admissible level $k$. Then the sheaf of coinvariants $\VV_{1,n}(L_k(\g);W^\bullet)$ is a vector bundle on $\Mbar_{1,n}$.
	\end{corollary}
	\begin{proof}
		The result follows from \cite[Corollary~5.2.6]{DGK25}, whose hypotheses are:
		\begin{itemize}
			\item $V=L_k(\g)$ is strongly unital and $C_1$-cofinite;
			\item the insertions are simple modules with rational conformal weights;
			\item the coinvariants of the original family and of its one-node smoothings are coherent.
		\end{itemize}
		Recall that $L_k(\g)$ is $C_1$-cofinite in the sense of \cite{KL}, since it is strongly generated by $V_1=\g$ by \eqref{eq:bundle-words}, and strongly unital by Theorem~\ref{thm:strongunit}. By Lemma~\ref{lm:arakawa} and additivity of coinvariants we may assume $W^i=\hat L_k(\la_i)$ with $\la_i\in\Pr^k_\Z$; these are simple, with rational conformal weights $h_{\la_i}$ (\S\ref{subsec:coinvariants}). The coherence of coinvariants on $\Mbar_{1,n}$ is Theorem~\ref{thm:coherence}. The coherence of a one-node smoothing family over a formal disk is shown by first establishing $\dim[W^\bullet]_{(C_0,P_\bullet)}<\infty$ by Theorem~\ref{thm:coherence} and base change \cite[Lemma~4.1.1]{DGK25}, and then applying \cite[Proposition~4.3.4]{DGK25}. Hence $\VV_{1,n}(L_k(\g);W^\bullet)$ is a vector bundle.
	\end{proof}
	
	\subsection{The rank in genus one counts the blocks of the Zhu algebra}\label{subsec:rank}
	
\begin{figure}[htbp]
		\centering
		\begin{tikzpicture}[dot/.style={circle,draw,fill,inner sep=1pt},decoration=snake]
			\coordinate (A) at (-0.5,0);
			\draw (A) ellipse (1.5 and 0.75);
			\node[dot,label=$P$] at (-1.4,0) {};
			\node[label=below:{smooth fibre}] at ($(A)+(0,-1.1)$) {};
			\draw[bend left=45] (-1,-0.23) to (0,-0.23);
			\draw[bend right=45] (-1.1,-0.15) to (0.1,-0.15);
			\path[draw,decorate,->] (1.05,0) -- (2.4,0);
			\coordinate (B) at (4,0);
			\draw (B) ellipse (1.5 and 0.75);
			\node[dot,label=$P$] at (3.1,0) {};
			\node[label=below:{$(C_0,P)$}] at ($(B)+(-0.2,-1.1)$) {};
			\draw[bend left=45] (3.3,-0.46) to (4.7,-0.46);
			\draw[bend right=60] (3.2,-0.34) to coordinate (mB) (4.8,-0.34);
			\node[dot,label=$Q$] at (mB) {};
			\path[draw,<-] (5.7,0) -- node[above] {$\eta$} (6.6,0);
			\coordinate (C) at (8,0);
			\draw (C) circle (1.1);
			\node[dot,label=$1$] at ($(C)+(-0.2,0.4)$) {};
			\node[dot,label=below:$0$] at ($(C)+(0.6,-0.3)$) {};
			\node[dot,label=below:$\infty$] at ($(C)+(-0.5,-0.3)$) {};
			\node[label=below:{$\mathbb P^1$}] at ($(C)+(0,-1.1)$) {};
		\end{tikzpicture}
		\caption{The normalization $\eta$ of $C_0$ identifies $Q_+=0$ and $Q_-=\infty$ at the node $Q$.}
		\label{fig:nodal-elliptic}
	\end{figure}
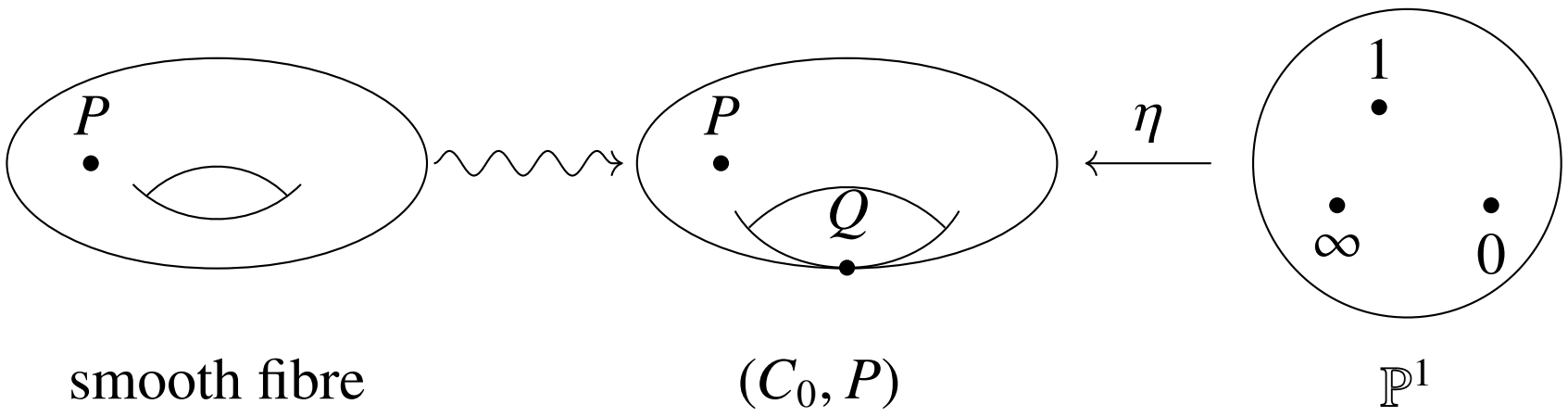

	Let $z$ be the coordinate of $\mathbb P^1$, and let $C_0$ be the rational nodal curve obtained from $\mathbb P^1$ by
	identifying $Q_+=0$ with $Q_-=\infty$, with normalization $\eta\colon\mathbb P^1\to C_0$. We mark
	$P=\eta(1)$ and use the formal coordinates $t=z-1$ at $1$, $s_+=z$ at $Q_+$ and $s_-=z^{-1}$ at $Q_-$.
	Then $C_0\setminus P$ is affine, and $(C_0,P)$ is the boundary point of $\Mbar_{1,1}$, see Figure~\ref{fig:nodal-elliptic} and \cite[Section 4.b]{GL25}.
	
	Note that the chosen formal coordinate $t$ at $P$ identifies the space of coinvariants $[V]_{(C_0,P,t)}$ with the fibre $[V]_{(C_0,P)}$ of $\VV_{1,1}(V;V)$ at $(C_0,P)$ \cite[Remark~8.7.3(3)]{DGT24}.
	
	Since $V$ is $C_1$-cofinite (proof of Corollary~\ref{thm:bundle}), the map $w\mapsto w\o1$ induces
	an isomorphism \cite[Lemma~4.4.4]{DGK25}
	\begin{equation}\label{eq:threepointgenusone}
		[V]_{(C_0,P,t)}\cong[V\o\fA]_{(\mathbb P^1,P\sqcup Q_\pm,t\sqcup s_\pm)}.
	\end{equation}
	Here $\fA=\Phi^\L(\A)\o_\A\Phi^\sR(\A)$ (Definition~\ref{df:mta}), and $\scrU$ acts on $\fA$ at
	$Q_+$ by left multiplication and at $Q_-$ by $u.\mathfrak a=\mathfrak a\,\theta(u)$
	\eqref{eq:involution}, as in \cite[Definition~2.2]{DGK22}. We identify
	$\fA_{0,0}=\A\o_\A\A$ with $\A$. Let $U=\mathbb P^1\setminus\{0,1,\infty\}$. By the definition of coinvariants, 
	\[
	[V\o\fA]_{(\mathbb P^1,P\sqcup Q_\pm,t\sqcup s_\pm)}= (V\o \fA)/ \Rel,\quad \mathrm{where}\quad \Rel=\LL_U(V). (V\o \fA).
	\]
	
	To better understand $\Rel$ in this case, we briefly describe the action of sections of chiral Lie algebra $\LL_U(V)$ on $V\o\fA$, see also \cite[Proposition~2.10]{Liu26}.
	
	In the trivialization of $\mathscr V_{\mathbb P^1}$ over $\mathbb P^1\setminus\{\infty\}$
	given by $z$, the sections of $\mathscr V_{\mathbb P^1}\o\omega_{\mathbb P^1}$ over $U$ are spanned by $u\o f\,dz$ with
	$u\in V$ homogeneous and $f\in\C[z,z^{-1},(z-1)^{-1}]$.
	Let $f^{(0)}\in\C(\!(z)\!)$, $f^{(1)}\in\C(\!(t)\!)$ and $f^{(\infty)}\in\C(\!(z^{-1})\!)$ be the Laurent expansions of $f$ at $0$, $1$ and $\infty$, respectively. Note that $[V\o\fA]_{(\mathbb P^1,P\sqcup Q_\pm,t\sqcup s_\pm)}$ is a three-point coinvariants on $\mathbb P^1$, with the $V$-module $V$ is attached at
	$P\in\mathbb P^1$, the left $\fA$-structure is attached at $Q_+$, and the
	right $\fA$-structure is attached at $Q_-$. Then the section
	$u\o f\,dz\in\LL_U(V)$ acts on $V$ by $u\o f^{(1)}$ and on $\fA$ at $Q_+$
	by left multiplication by $u\o f^{(0)}$. In the coordinate $s_-=z^{-1}$,
	it acts at $Q_-$ by $-\theta(u\o f^{(\infty)})$, where $\theta$ is the
	anti-involution in \eqref{eq:involution}. 
	Since $\theta^2=\Id$, the action on $\mathfrak a\in\fA$ at $Q_-$ is given by
	\[
	\bigl(-\theta(u\o f^{(\infty)})\bigr).\mathfrak a
	=-\mathfrak a\,\theta^2(u\o f^{(\infty)})
	=-\mathfrak a\,(u\o f^{(\infty)}).
	\]
	Now let $u=a\in\g$ and $j\in\Z$. Since $z^j=s_-^{-j}$, the local mode of the section $a\o z^j dz$
	at $Q_-$ is $a(-j)$, as in Step~2 of the proof of Theorem~\ref{thm:coherence}.
	Since $\wt a=1$ and $L(1)a=0$, we have $\theta(a(-j))=-a(j)$ by \eqref{eq:involution}.
	Hence $a\o z^j dz$ acts on $\fA$ at $Q_-$ by $\mathfrak a\mapsto-\mathfrak a\,a(j)$.

	\begin{theorem}\label{prop:nodal-fibre}
		Assume $k\neq-h^\vee$. Then $[V]_{(C_0,P,t)}\cong\A/[\A,\A]$.
	\end{theorem}
	\begin{proof}
		In view of \eqref{eq:threepointgenusone}, it suffices to show that $$(V\o \fA)/ \Rel\cong \A/[\A,\A].$$ 
		\noindent{\bf Step 1.} We first show that $V\o\fA=\vac\o\A+\Rel$ and $\vac\o[\A,\A]\subset\Rel$. 
		
		Let $a\in\g$. 
		For
		$f=(z-1)^{-m}$ with $m\geq1$ we have $f^{(1)}=t^{-m}$, $f^{(0)}\in\C[\![z]\!]$ and
		$f^{(\infty)}\in z^{-m}\C[\![z^{-1}]\!]$. 
		Then by the definition of chiral Lie algebra action \eqref{eq:chiral-action}, for any $v\in V$ and $\mathfrak a\in\fA$, we have
		\[
		a(-m)v\o\mathfrak a\equiv-v\o\bigl((a\o f^{(0)})\,\mathfrak a-\mathfrak a\,(a\o f^{(\infty)})\bigr)
		\mod\Rel.
		\]
		It follows from \eqref{eq:bundle-words} and induction on the length of spanning elements of $V$ that $V\o\fA=\vac\o\fA+\Rel$.
		Now let $f=z^j$ with $j\in\Z$, the expansion $f^{(1)}=(1+t)^j$ lies in $\C[\![t]\!]$ and $a(i)\vac=0$ for
		$i\geq0$, while $f^{(0)}=f^{(\infty)}=z^j$. Hence
		\begin{equation}\label{eq:rank-commutator}
			\vac\o\bigl(a(j)\,\mathfrak a-\mathfrak a\,a(j)\bigr)\in\Rel,\qquad \mathfrak a\in\fA,\ j\in\Z.
		\end{equation}
		Recall the spanning sets of $F_d$ and $F'_e$ in \eqref{eq:F_d} and \eqref{eq:F'_d}.
		By \eqref{eq:PhiL}, \eqref{eq:PhiR}, and the PBW theorem for $\hat\g$, we have
		$\Phi^\L(\A)_d=F_d.\A$ and $\Phi^\sR(\A)_{-e}=\A.F'_e$.

		Let $x\in\Phi^\L(\A)_d$ and $y\in\Phi^\sR(\A)_{-e}$. Then $x\o_\A y\in\fA_{d,-e}$. We show by induction on $d+e$	that 
		\begin{equation}\label{eq:vactensorArel}
			\vac\o(x\o_\A y)\in\vac\o\A+\Rel.
		\end{equation}
		If $d=e=0$, this follows from
		$\fA_{0,0}=\A\o_\A\A\cong\A$. Suppose $d>0$. By \eqref{eq:F_d}, we may assume
		$x=a(-m)x'$ for some $a\in\g$, $1\leq m\leq d$, and $x'\in\Phi^\L(\A)_{d-m}$.
		By \eqref{eq:rank-commutator} with $j=-m$, we have
		\[
		\vac\o\bigl(a(-m)x'\o_\A y\bigr)\equiv\vac\o\bigl(x'\o_\A y\,a(-m)\bigr)\pmod{\Rel}.
		\]
		If $m>e$, then $y\,a(-m)=0$ by \eqref{eq:PhiR}. Otherwise $y\,a(-m)\in\Phi^\sR(\A)_{-(e-m)}$. Since $(d-m)+(e-m)<d+e$, 
		it follows from induction that $\vac\o\bigl(x'\o_\A y\,a(-m)\bigr)\in \A\o \A+\Rel$, and we are done.
		It remains to consider the case $d=0$ and $e>0$. Similarly, by \eqref{eq:F'_d} we may assume
		$y=y'a(m)$ with $1\leq m\leq e$. Then by \eqref{eq:rank-commutator} with $j=m$, 
		\[
		\vac\o\bigl(x\o_\A y'a(m)\bigr)\equiv\vac\o\bigl(a(m)x\o_\A y'\bigr)=0\pmod{\Rel},
		\]
		where the last equality follows from $x\in\Phi^\L(\A)_0$ and $a(m)x=0$ in $\Phi^\L(\A)$ \eqref{eq:PhiL}. 
		In particular, by \eqref{eq:vactensorArel} and $V\o\fA=\vac\o\fA+\Rel$, we have $V\o\fA=\vac\o\A+\Rel$.
		
		Recall from Section~\ref{subsec:admissible-affine} that $\A\cong U(\g)/J_k$.
		For $a\in\g$, write $[a]=[a(-1)\vac]\in\A$. On the bottom degrees of $\Phi^\L(\A)$
		and $\Phi^\sR(\A)$, the zero mode $a(0)$ acts by left and right multiplication by $[a]$, respectively.
		Thus \eqref{eq:rank-commutator} with $j=0$ gives $\vac\o([a]b-b[a])\in\Rel$ for all $b\in\A$.
		Since $\A$ is spanned by products of $[a]$, it follows by induction on the length of a product, using
		\begin{equation}\label{eq:commutator-generators}
			[b_1b_2,c]=[b_1,b_2c]+[b_2,cb_1],\qquad b_1,b_2,c\in\A,
		\end{equation}
		that $\vac\o[\A,\A]\subset\Rel$.
		Hence we have a surjective linear map
		\begin{equation}\label{eq:nodal-beta}
			\beta\colon\A/[\A,\A]\ra(V\o\fA)/\Rel,\qquad
			b+[\A,\A]\mapsto\vac\o b+\Rel.
		\end{equation}
		
		\noindent{\bf Step 2.} We associate a conformal block to each trace function on $\A$.
		Let $\tau\colon\A\to\C$ be a linear functional such that $\tau(bc)=\tau(cb)$ for all $b,c\in\A$.
		For homogeneous $v\in V$, $x\in\Phi^\L(\A)_d$, and $y\in\Phi^\sR(\A)_{-e}$, we define
		\begin{equation}\label{eq:nodal-trace}
			\Psi_\tau(v\o x\o y)=\tau\bigl(y\star(v_{(n)}x)\bigr),\qquad
			n=\wt v-1+d-e,
		\end{equation}
		where $v_{(n)}x\in\Phi^\L(\A)_e$, and so $y\star(v_{(n)}x)\in\A$ by \eqref{eq:RealStar}.
		Since $v_{(n)}$ commutes with the right $\A$-action on $\Phi^\L(\A)$, the
		$\A$-bilinearity of \eqref{eq:RealStar} gives, for $b\in\A$,
		\[
		\tau\bigl(y\star(v_{(n)}(xb))\bigr)
		=\tau\bigl((y\star(v_{(n)}x))b\bigr)
		=\tau\bigl(b(y\star(v_{(n)}x))\bigr)
		=\tau\bigl((by)\star(v_{(n)}x)\bigr).
		\]
		Hence \eqref{eq:nodal-trace} is a well-defined linear functional on $V\o\fA$.
		
		We now show that $\Psi_\tau(\Rel)=0$. Indeed, by \eqref{eq:chiral-action}, it suffices to consider
		$\sigma=u\o f\,dz$ with $u\in V$ homogeneous and $f=z^i(z-1)^l$, $i,l\in\Z$.
		Note that the expansions of $f$ at $P$, $Q_+$, and $Q_-$ are
		\[
		f^{(1)}=t^l(1+t)^i,\qquad f^{(0)}=(-1)^l z^i(1-z)^l,\qquad
		f^{(\infty)}=z^{i+l}(1-z^{-1})^l,
		\]
		respectively. Let $p=\wt u+\wt v-2+d-e-i-l$. Recall the Jacobi identity on the $V$-module
		$\Phi^\L(\A)$ \cite{FLM,LL} 
		\begin{equation}\label{eq:nodal-mode-jacobi}
			0=\sum_{j\geq0}\binom{i}{j}(u_{(l+j)}v)_{(i+p-j)}x
			+\sum_{j\geq0}(-1)^{l+j}\binom{l}{j}v_{(p+l-j)}u_{(i+j)}x
			-\sum_{j\geq0}(-1)^j\binom{l}{j}u_{(i+l-j)}v_{(p+j)}x.
		\end{equation}
		Each sum is finite by lower truncation, and each term belongs to $\Phi^\L(\A)_e$.
		Let $\xi=v\o(x\o_\A y)$ and denote the three local actions on $\xi$ by
		$\sigma_P.\xi$, $\sigma_{Q_+}.\xi$, and $\sigma_{Q_-}.\xi$, as in
		\cite[Proposition~2.10, (2.15)--(2.18)]{Liu26}. By \eqref{eq:nodal-trace}
		and the expansions of $f$ at $P$, $Q_+$, and $Q_-$, we have
		\begin{equation}\label{eq:nodal-local-traces}
			\begin{aligned}
				\Psi_\tau(\sigma_P.\xi)
				&=\sum_{j\geq0}\binom{i}{j}
				\tau\bigl(y\star((u_{(l+j)}v)_{(i+p-j)}x)\bigr),\\
				\Psi_\tau(\sigma_{Q_+}.\xi)
				&=\sum_{j\geq0}(-1)^{l+j}\binom{l}{j}
				\tau\bigl(y\star(v_{(p+l-j)}u_{(i+j)}x)\bigr),\\
				\Psi_\tau(\sigma_{Q_-}.\xi)
				&=-\sum_{j\geq0}(-1)^j\binom{l}{j}
				\tau\bigl((y\,u_{[i+l-j]})\star(v_{(p+j)}x)\bigr)\\
				&=-\sum_{j\geq0}(-1)^j\binom{l}{j}
				\tau\bigl(y\star(u_{(i+l-j)}v_{(p+j)}x)\bigr),
			\end{aligned}
		\end{equation}
		where the last equality follows from Lemma~\ref{lm:star}. Applying the map 
		$w\mapsto\tau(y\star w)$ to the Jacobi identity \eqref{eq:nodal-mode-jacobi} and using
		\eqref{eq:chiral-action} and \eqref{eq:nodal-local-traces}, we have
		\[
		\Psi_\tau(\sigma.\xi)
		=\Psi_\tau(\sigma_P.\xi)+\Psi_\tau(\sigma_{Q_+}.\xi)
		+\Psi_\tau(\sigma_{Q_-}.\xi)=0.
		\]
		Thus $\Psi_\tau(\Rel)=0$. 
		
		Finally, $\vac_{(-1)}=\Id$, it follows from \eqref{eq:nodal-trace} that
		$\Psi_\tau(\vac\o b)=\tau(b)$ for all $b\in\A$. Hence every linear functional on $\A/[\A,\A]$
		factors through $\beta$ \eqref{eq:nodal-beta}, and so $\ker\beta=0$. Then by Step~1, $\beta$ is an isomorphism.
	\end{proof}
	
	\begin{corollary}\label{cor:rank}
		Let $k$ be admissible. Then the vector bundle $\VV_{1,1}(L_k(\g);L_k(\g))$ on $\Mbar_{1,1}$ has rank
		$|[\Pr^k]|$, the number of blocks of $\A$ in \eqref{eq:blockdec}.
	\end{corollary}
	\begin{proof}
		The module $L_k(\g)=\hat L_k(0)$ is ordinary, so $\VV_{1,1}(L_k(\g);L_k(\g))$ is a vector bundle by
		Corollary~\ref{thm:bundle}. As $\Mbar_{1,1}$ is connected, its rank is the dimension of its fibre
		$[L_k(\g)]_{(C_0,P,t)}$ at $(C_0,P)$ (\S\ref{subsec:coinvariants}), which is $\dim\A/[\A,\A]$ by
		Theorem~\ref{prop:nodal-fibre}. By \eqref{eq:blockdec},
		\[
		\A/[\A,\A]=\bigoplus_{[\la]\in[\Pr^k]}\A_\la/[\A_\la,\A_\la],
		\]
		and we show that each summand is $\C$. Let $Z$ be the centre of $U(\g)$. The adjoint action of $\g$
		on $U(\g)$ is locally finite and completely reducible, so $U(\g)=Z\op[\g,U(\g)]$, and
		$[U(\g),U(\g)]=[\g,U(\g)]$ by \eqref{eq:commutator-generators}. The ideal $J_\la$ is
		$\ad$-stable, so likewise $J_\la=(J_\la\cap Z)\op[\g,J_\la]$ with $[\g,J_\la]\subset[\g,U(\g)]$.
		Hence
		\[
		\A_\la/[\A_\la,\A_\la]=U(\g)/\bigl(J_\la+[\g,U(\g)]\bigr)\cong Z/(J_\la\cap Z).
		\]
		The centre acts on the highest-weight module $L(\la)$ by its central character $\chi_\la$, so
		$J_\la\cap Z=\ker\chi_\la$ and $Z/(J_\la\cap Z)\cong\C$.
	\end{proof}
	
	\begin{example}\label{ex:rank-sl2}
		Let $\g=\sl_2$ with $k+2=p/q$ as in \eqref{eq:admissible-level}. We identify $\la\in\h^*$ with $\<\la,\al^\vee\>$, where $\al$ is the positive root. Then the admissible weights are
		\[
		\la_{r,s}=r-s(k+2),\quad 0\leq r\leq p-2,\quad 0\leq s\leq q-1.
		\]
		Recall that $[\la]=(W\circ\la)\cap\Pr^k$, with
		the Weyl group $W=\{1,s_\al\}$ and $\<\rho,\al^\vee\>=1$. Hence, by the definition of the shifted action in Section~\ref{subsec:admissible-affine}, we have
		\[
		s_\al\circ\la=s_\al(\la+\rho)-\rho=-\la-2.
		\]
	Since $\gcd(p,q)=1$, the weight $\la_{r,s}=r-sp/q\in P_+$  if and only if $s=0$.
Then we have $\Pr^k_\Z=\{\la_{r,0}:0\leq r\leq p-2\}$. For each $\la_{r,0}\in \Pr^k_\Z$, note that
		$s_\al\circ \la_{r,0}=-\la_{r,0}-2$ is a negative integer, which is not in $\Pr^k$. 
It follows that $[\la_{r,0}]=\{\la_{r,0} \}$.
		For $1\leq s\leq q-1$, we have
		\[
		s_\al\circ\la_{r,s}=-r-2+\frac{sp}{q}
		=(p-2-r)-\frac{(q-s)p}{q}=\la_{p-2-r,q-s},
		\]
with $0\leq p-2-r\leq p-2$ and $0\leq q-s\leq q-1$. Hence
		$[\la_{r,s}]=\{\la_{r,s},\la_{p-2-r,q-s}\}$ has two elements. 
		
Therefore,
		$[\Pr^k]$ consists of $p-1$ ordinary classes corresponding to elements in $\Pr^k_\Z$, and $(p-1)(q-1)/2$ classes of two non-ordinary
		weights. So $\VV_{1,1}(L_k(\sl_2);L_k(\sl_2))$ has rank $(p-1)(q+1)/2$ on $\Mbar_{1,1}$. For $k=-\frac12$ with $p=3$ and $q=2$, 
		the rank of this bundle is $3$, while $L_{-1/2}(\sl_2)$ has two ordinary simple modules.
	\end{example}
	
	\begin{remark}\label{rem:higher-genus}
		Let $Z_2\subset\Mbar_{2,1}$ be the closure of the locus of two rational curves, each with one self-node,
		joined at a separating node. For $g\geq3$, let $Z_g\subset\Mbar_{g,1}$ be the image of $Z_2$ under
		clutching with a fixed two-pointed curve consisting of $\mathbb P^1$ with $g-2$ one-nodal rational tails
		and both markings on $\mathbb P^1$. 
		
		Then for $V=L_{-1/2}(\sl_2)$ and $g\geq2$, one can show that the sheaf
		$\VV_{g,1}(V;V)$ is not coherent on any open substack of $\Mbar_{g,1}$ meeting $Z_g$. We omit the details of the proof for reasons of length of this paper.
		Therefore, although the admissible affine VOAs 
		$L_k(\g)$ satisfy the strong identity condition by Theorem~\ref{thm:strongunit}, this condition alone does not imply	that their sheaves of coinvariants are vector bundles on $\Mbar_{g,n}$ for	$g\geq2$.
	\end{remark}


\end{document}